\documentclass[11pt,reqno]{amsart}
\usepackage{amsmath,amssymb,amsfonts,mathtools}
\usepackage[a4paper,margin=27mm]{geometry}

\numberwithin{equation}{section}
\newtheorem{thm}{Theorem}[section]
\newtheorem{lem}[thm]{Lemma}
\newtheorem{prop}[thm]{Proposition}
\newtheorem{cor}[thm]{Corollary}
\theoremstyle{definition}
\newtheorem{defn}[thm]{Definition}
\newtheorem{rem}[thm]{Remark}
\newtheorem{ex}[thm]{Example}
\newcommand{\D}{\mathbb D}\newcommand{\T}{\mathbb T}\newcommand{\C}{\mathbb C}\newcommand{\G}{\mathbb G_E}\newcommand{\K}{\mathcal K}\newcommand{\N}{\mathbb N_0}
\title[Hardy spaces and Bergman kernels]{Boundary geometry, Hardy spaces and Bergman kernels on a seven-dimensional generalized tetrablock}
\author{Aparna Gupta, \, Shubhankar Mandal, \, Avijit Pal, \ and \, Bhaskar Paul}
\address[A. Gupta] {Department of Mathematics, IIT Bhilai, 6th Lane Road, Jevra, Chhattisgarh 491002}
	\email{A. Gupta:aparnagupta@iitbhilai.ac.in}
	
\address[S. Mandal]{Department of Mathematics, IIT Bhilai, 6th Lane Road, Jevra, Chhattisgarh 491002}
\email{S. Mandal:shubhankarm@iitbhilai.ac.in}

\address[A. Pal]{Department of Mathematics, IIT Bhilai, 6th Lane Road, Jevra, Chhattisgarh 491002 }
\email{A. Pal:avijit@iitbhilai.ac.in}
\address[B. Paul]{Department of Mathematics, IIT Bhilai, 6th Lane Road, Jevra, Chhattisgarh 491002}
	\email{B. Paul:bhaskarpaul@iitbhilai.ac.in} 
\begin{document}
\begin{abstract}
We investigate the geometric and function-theoretic structure
of the seven-dimensional generalized tetrablock arising from
the structured singular value associated with diagonal
perturbations of $3\times 3$ complex matrices. We characterize
its distinguished boundary through complementary-coordinate
reflection identities and an extremal condition on the
highest-order coordinate, and show that every distinguished
boundary point is a polynomial peak point. An explicit
construction of boundary-attached analytic discs yields a
family of complex geodesics passing through every point of
the domain. By realizing the symmetrized tridisc as a
holomorphic retract, we establish the failure of the global
Lempert equality. We construct a torus-invariant probability
measure with full support on the distinguished boundary and
establish the holomorphic realization of the associated
Hardy space. The natural multigrading induced by the torus
action yields an orthogonal decomposition, an explicit
Hilbert series and a moment-matrix representation of the
Szeg\H{o} kernel. For the volume Bergman space, we establish
polynomial density and obtain an absolutely and locally
uniformly convergent kernel expansion in terms of positive
definite moment matrices. Furthermore, the realization of
the domain as a family of balanced convex fibres over the
tetrablock leads to a matrix-weighted Bergman space
decomposition and a corresponding fibrewise representation
of the Bergman kernel. Finally, we establish a comparison
between the Hardy and Bergman kernels in the
positive-semidefinite kernel order, together with
corresponding inequalities for their homogeneous moment
matrices.
\end{abstract}


\maketitle
\section{Introduction}\label{sec:introduction}
\subsection{Background and motivation}
Domains defined by the nonvanishing of structured determinant polynomials arise naturally at the intersection of several complex variables, interpolation theory and multivariable operator theory. The structured singular value was introduced in the study of robust control \cite{Doyle}. The tetrablock and its generalizations provide geometric settings for the associated interpolation problems \cite{AWY,Zapalowski,Zwonek}. In the case of three scalar diagonal blocks, the defining multiaffine polynomial has seven nonconstant coefficients. The resulting domain offers a setting in which to investigate how polynomial stability determines boundary geometry, intrinsic distances and reproducing kernels.
The purpose of this article is to develop these connections through two structural features: reflection of complementary coordinates on the distinguished boundary and the weighted action of the three-dimensional torus. The former leads to boundary-attached analytic discs, while the latter produces finite-dimensional homogeneous subspaces in both boundary and volume Hilbert spaces. Our companion manuscript \cite{Companion} uses the boundary and Hardy-space results proved here to establish the Brown--Halmos characterization, operator models and failure of rational dilation. The present article contains the proofs of the shared function-theoretic prerequisites; the companion article recalls them without repetition.

Throughout, $I=\{1,2,3\}$, $x_\varnothing=1$, and $t=x_I$. For $J\subseteq I$, put $z_J=\prod_{j\in J}z_j$. We adopt the coefficient-domain convention for $E=E(3;3;1,1,1)$:
\[
R_{\mathbf{x}}(\textbf{z})=\sum_{J\subseteq I}(-1)^{|J|}x_Jz_J,
\qquad \G=\{\textbf{x}:R_{\mathbf{x}}(\textbf{z})\ne0\text{ on }\overline\D^3\}.
\]
Write $\Gamma_E=\overline{\G}$. The principal-minor realization identifying this convention with the matrix-image description is established in the introduction of \cite{Companion}.
We first establish boundedness, the closure description and the weighted radial action. The distinguished boundary is then characterized by the extremal condition $|t|=1$. Splitting the defining polynomial into $Q-z_3P$ reduces stability to a bivariate nonvanishing condition and a bound on $P/Q$. Reflection yields the complementary-coordinate identities on the extremal set. Explicit analytic discs through interior points establish a boundary maximum principle, and polynomial peak functions identify this set with the Shilov boundary. The uniform-algebra framework is that of \cite{Gamelin}.
The equality of the Carath\'eodory distance and the Lempert function on bounded convex domains originates in Lempert's work \cite{Lempert}; see also \cite{JP}. For the present domain, diagonal restriction and polarization, using the Grace--Walsh--Szeg\H{o} theorem \cite{RS}, give a holomorphic retraction onto the symmetrized tridisc. The failure of the triangle inequality for the Lempert function of the latter domain \cite{NPZ} therefore transfers to $\G$. In particular, global Lempert equality fails. This obstruction does not preclude individual complex geodesics: the coordinate discs and the boundary-attached discs admit explicit holomorphic left inverses.
The boundary geometry provides the starting point for a Hardy-space construction. We use the analytic discs to construct a probability measure, average over the torus and incorporate a full-support measure. The resulting invariant measure $\mu$ satisfies a volume domination inequality, which gives bounded point evaluations and an injective holomorphic realization of the polynomial closure in $L^2(\K,\mu)$. The construction uses standard ideas from polydisc function theory and compact-group harmonic analysis \cite{Rudin,Folland}.
The weighted torus action assigns a multidegree in $\N^3$ to each monomial. Distinct weights are orthogonal, and each homogeneous space is finite dimensional. The associated Hilbert series records their dimensions. Within a fixed weight, monomials need not be orthogonal, so the Szeg\H{o} kernel is expressed using inverses of positive definite Gram matrices. We establish convergence, normalization, transformation properties and a shift relation for these matrices. The Hardy kernel depends on the specified boundary measure; no canonical measure is asserted.
In contrast to the boundary construction, the volume Bergman space uses ordinary Lebesgue measure. The general reproducing-kernel framework \cite{Aronszajn} and Bergman-space methods \cite{Krantz,Zhu}, together with torus symmetry, yield polynomial density and an absolutely locally uniformly convergent moment-matrix expansion of the Bergman kernel. Related approaches to kernels on coefficient domains include the work on the symmetrized polydisc \cite{EZ} and proper-map transformation methods \cite{Bell}.
A second representation exploits the decomposition $R_{\mathbf{x}}=Q-z_3P$. The domain fibres over the stable bivariate coefficient domain, with four-dimensional fibres that are balanced convex norm balls. Their homogeneous moments define continuous positive definite matrix weights. Fourier decomposition in the fibre variables then identifies the volume Bergman space with an orthogonal sum of matrix-weighted holomorphic spaces on the base. This is related in spirit to weighted-kernel constructions of Forelli--Rudin type \cite{Englis}, but the weights here are matrix-valued. The resulting kernel expansion complements the torus moment-matrix formula. Finally, the volume domination inequality yields a comparison of the Hardy and Bergman kernels in the positive-kernel order, together with corresponding inequalities for the homogeneous Gram matrices. Neither representation presupposes a closed-form evaluation of the moments.

Section~\ref{sec:geometry} establishes the geometric preliminaries, including stability, boundedness and the radial action. Section~\ref{sec:distinguished-boundary} develops reflection identities, boundary-attached analytic discs and the characterization of the distinguished boundary by polynomial peak functions. Section~\ref{sec:Lempert} studies the symmetrized-tridisc retract, the failure of global Lempert equality and explicit complex geodesics.
Section~\ref{sec:Hardy-space} constructs the invariant boundary measure and establishes the holomorphic realization of the Hardy space and its coordinate multipliers. Section~\ref{sec:Szego} develops the multigrading, Hilbert series, moment matrices and Szeg\H{o} kernel, including normalization, kernel comparison and the moment shift relation. Finally, Section~\ref{sec:Bergman} establishes polynomial density in the volume Bergman space, derives the moment-matrix kernel formula, studies convex fibres and their volume moments, and obtains the matrix-weighted decomposition and fibrewise kernel representation. It concludes with the Hardy--Bergman comparison.

\section{Geometric preliminaries}\label{sec:geometry}
The weighted radial action is fundamental for both the boundary and the Hilbert-space constructions.
\begin{prop}\label{radial}
The domain $\G$ is bounded, open and contractible. Moreover,
\[\Gamma_E=\{\textbf{x}: R_{\mathbf{x}}(\textbf{z})\ne0\text{ on }\D^3\}.\]
For $\bold{\omega}\in\overline\D^3$, the map $L_{\bold{\omega}}(\textbf{x})_J=\bold{\omega}_Jx_J$ preserves $\Gamma_E$; if all $|\omega_j|<1$, its image lies in $\G$. For $\bold{\omega}\in\T^3$ it is an automorphism of $\G$.
\end{prop}
\begin{proof}
Openness follows from compactness of the closed polydisc. For each nonempty $J$, set variables outside $J$ equal to zero and the others equal to $\lambda$. The resulting polynomial has constant coefficient one and no zeros on the closed disc. Factoring it as a product of at most $|J|$ factors $1-a_k\lambda$, with $|a_k|<1$, gives $|x_J|<1$ (including the case of degree less than $|J|$). Thus the domain is bounded. The identity $R_{L_\omega \textbf{x}}(\mathbf{z})=R_{\mathbf{x}}(\omega_1z_1,\omega_2z_2,\omega_3z_3)$ proves the action assertions, using the closure description. That description follows from Hurwitz's theorem for the forward inclusion (or restriction to complex lines through zero), and from $L_{(r,r,r)}\textbf{x}\to \textbf{x}$ for the reverse inclusion. The same radial action contracts the domain to zero.
\end{proof}
\section{The distinguished boundary}
\label{sec:distinguished-boundary}
The uniform-algebra terminology used below follows \cite{Gamelin}.

The distinguished boundary of a bounded domain plays a fundamental
role in understanding its function-theoretic and operator-theoretic
structure. In particular, an explicit description of the
distinguished boundary provides a natural framework for the
construction of Hardy spaces, the study of multiplication operators,
and the development of a theory of Toeplitz operators associated
with the domain.
In this section, we establish a complete characterization of the
distinguished boundary of $\G$. We show that the distinguished
boundary coincides with the subset of $\Gamma_E$ on which the
modulus of the highest-order coordinate attains its maximum
possible value. Furthermore, we obtain an explicit description
of this set in terms of certain reflection identities involving
complementary coordinates.
An important ingredient in our approach is the construction of
analytic discs passing through arbitrary points of $\G$ and
having their boundary values in the extremal set of the
highest-order coordinate. These analytic discs enable us to
establish that the extremal set is a closed boundary for the
uniform algebra $A(\G)$. Subsequently, by constructing a
polynomial peak function at each point of this set, we establish
that it is precisely the Shilov boundary of $A(\G)$.
Throughout this section, we write
\(
I=\{1,2,3\}
\)
and identify a point of $\Gamma_E$ with
\(
\textbf{x}=(x_1,x_2,x_3,x_{12},x_{13},x_{23},t),
\)
where $t=x_{123}$.
The polynomial associated with $x$ is given by
\[
\begin{aligned}
R_{\mathbf{x}}(z_1,z_2,z_3)
={}1-x_1z_1-x_2z_2-x_3z_3
+x_{12}z_1z_2+x_{13}z_1z_3
+x_{23}z_2z_3-tz_1z_2z_3.
\end{aligned}
\]
For convenience, we write $u=z_1$ and $v=z_2$ and decompose
$R_{\mathbf{x}}$ in the form
\begin{equation}\label{eq:QP-decomposition}
R_{\mathbf{x}}(u,v,z_3)=Q(u,v)-z_3P(u,v),
\end{equation}
where
\begin{equation}\label{eq:Q-polynomial}
Q(u,v)=1-x_1u-x_2v+x_{12}uv
\end{equation}
and
\begin{equation}\label{eq:P-polynomial}
P(u,v)=x_3-x_{13}u-x_{23}v+tuv.
\end{equation}
For a polynomial $F$ of bidegree at most $(1,1)$, we define
its reflection by
\[
F^\sim(u,v)
=
uv\overline{
F\left(\frac{1}{\bar u},\frac{1}{\bar v}\right)
},
\]
where the expression is interpreted polynomially at points
at which either $u$ or $v$ vanishes.
More explicitly, if
\(
F(u,v)=a+bu+cv+duv,
\)
then
\(
F^\sim(u,v)
=
\bar d+\bar c u+\bar b v+\bar a uv.
\)
Consequently,
\(
(F^\sim)^\sim=F
\)
and
\begin{equation}\label{eq:reflection-torus}
F^\sim(u,v)=uv\overline{F(u,v)},
\quad (u,v)\in\T^2.
\end{equation}
In particular,
\(
|F^\sim(u,v)|=|F(u,v)|\) for all \((u,v)\in\T^2.
\)
\subsection{Stability and reflection identities}
We begin by reformulating the polynomial nonvanishing
characterization of $\G$ and $\Gamma_E$ in terms of the
polynomials $Q$ and $P$ appearing in
\eqref{eq:QP-decomposition}. This formulation reduces the
stability problem for a polynomial in three variables to a
nonvanishing condition for a polynomial in two variables
together with a contractivity condition for an associated
rational function.
This observation will be used repeatedly in the subsequent
analysis of the distinguished boundary.
\begin{lem}\label{lem:QP-characterization}
Let $\mathbf{x}\in\mathbb C^7$, and let $Q$ and $P$ be the
polynomials defined by \eqref{eq:Q-polynomial} and
\eqref{eq:P-polynomial}. Then the following assertions hold.

\begin{enumerate}
\item[(i)] $\mathbf{x}\in\G$ if and only if $Q$ is nonvanishing
on $\overline{\D}^{\,2}$ and
\(
\sup_{(u,v)\in\overline{\D}^{\,2}}
\left|\frac{P(u,v)}{Q(u,v)}\right|<1.
\)

\item[(ii)] $\mathbf{x}\in\Gamma_E$ if and only if $Q$ is
nonvanishing on $\D^2$ and
\(
\left|\frac{P(u,v)}{Q(u,v)}\right|\leq 1, (u,v)\in\D^2.
\)
\end{enumerate}
\end{lem}

\begin{proof}
Suppose first that $\mathbf{x}\in\G$. By the polynomial
characterization of $\G$, the polynomial $R_{\mathbf{x}}$ is
nonvanishing on $\overline{\D}^{\,3}$.
Taking $z_3=0$, we obtain
\[
Q(u,v)=R_{\mathbf{x}}(u,v,0)\neq 0,
\quad (u,v)\in\overline{\D}^{\,2}.
\]
Thus the rational function $P/Q$ is holomorphic in a
neighbourhood of $\overline{\D}^{\,2}$.
Suppose that there exists $(u_0,v_0)\in
\overline{\D}^{\,2}$ such that
\(
|P(u_0,v_0)|\geq |Q(u_0,v_0)|.
\)
Since $Q(u_0,v_0)\neq 0$, it follows that
$P(u_0,v_0)\neq 0$. Define
\(
z_3^0=\frac{Q(u_0,v_0)}{P(u_0,v_0)}.
\)
Then $|z_3^0|\leq 1$ and
\(
R_{\mathbf{x}}(u_0,v_0,z_3^0)=0,
\)
which contradicts the nonvanishing of $R_{\mathbf{x}}$ on
$\overline{\D}^{\,3}$.
Consequently,
\(
\left|\frac{P(u,v)}{Q(u,v)}\right|<1
\)
for every $(u,v)\in\overline{\D}^{\,2}$. By compactness
of $\overline{\D}^{\,2}$, we obtain
\(
\sup_{\overline{\D}^{\,2}}
\left|\frac{P}{Q}\right|<1.
\)

Conversely, suppose that $Q$ is nonvanishing on
$\overline{\D}^{\,2}$ and that
\(
\sup_{\overline{\D}^{\,2}}\left|\frac{P}{Q}\right|<1.
\)
For every $(u,v,z_3)\in\overline{\D}^{\,3}$, we have
\[
R_{\mathbf{x}}(u,v,z_3)
=
Q(u,v)
\left(1-z_3\frac{P(u,v)}{Q(u,v)}\right).
\]
Since
\(
\left|z_3\frac{P(u,v)}{Q(u,v)}\right|<1,
\)
both factors in the preceding expression are nonzero.
Therefore $R_{\mathbf{x}}$ is nonvanishing on
$\overline{\D}^{\,3}$, and hence $\mathbf{x}\in\G$.

The proof of (ii) is analogous. Indeed, if $\mathbf{x}\in\Gamma_E$,
then $R_{\mathbf{x}}$ is nonvanishing on $\D^3$. Taking $z_3=0$
shows that $Q$ is nonvanishing on $\D^2$.
If
\(
|P(u_0,v_0)|>|Q(u_0,v_0)|
\)
for some $(u_0,v_0)\in\D^2$, then
\(
\left|\frac{Q(u_0,v_0)}{P(u_0,v_0)}\right|<1,
\)
which produces a zero of $R_{\mathbf{x}}$ in $\D^3$.
This is impossible.

Conversely, if $Q$ is nonvanishing on $\D^2$ and
$|P/Q|\leq 1$ on $\D^2$, then for every
$(u,v,z_3)\in\D^3$,
\[
\left|z_3\frac{P(u,v)}{Q(u,v)}\right|
\leq |z_3|<1.
\]
It follows that $R_{\mathbf{x}}$ is nonvanishing on $\D^3$.
Therefore $\mathbf{x}\in\Gamma_E$.
\end{proof}
The preceding lemma shows that every point of $\Gamma_E$
determines a rational Schur function on the bidisc. We next
establish a rigidity phenomenon that occurs when the modulus
of the highest-order coordinate is equal to one.
More precisely, the extremal condition $|t|=1$ forces the
numerator and denominator of the associated rational Schur
function to be related by reflection. This yields a collection
of identities connecting coordinates indexed by complementary
subsets of $I$. These identities may be regarded as
higher-dimensional analogues of the familiar reflection
identities on the distinguished boundaries of the symmetrized
bidisc and the tetrablock.

\begin{lem}\label{reflection}
Let $\mathbf{x}\in\Gamma_E$ and suppose that $|t|=1$. Then
\begin{equation}\label{eq:P-reflection-Q}
P=tQ^\sim.
\end{equation}
Consequently,
\begin{equation}\label{eq:complementary-reflection}
x_J=t\overline{x_{I\setminus J}}
\end{equation}
for every nonempty proper subset $J$ of $I$.
In particular,
\(
x_1=t\bar x_{23},
x_2=t\bar x_{13},
x_3=t\bar x_{12}.
\)
\end{lem}
\begin{proof}
Since $\mathbf{x}\in\Gamma_E$, Lemma
\ref{lem:QP-characterization} implies that $Q$ is
nonvanishing on $\D^2$ and
\begin{equation}\label{eq:P-Q-inequality}
|P(u,v)|\leq |Q(u,v)|,
\quad (u,v)\in\D^2.
\end{equation}
For $0<r<1$, define
\[
Q_r(u,v)=Q(ru,rv),
\quad
P_r(u,v)=P(ru,rv).
\]
Since $(ru,rv)\in\D^2$ whenever
$(u,v)\in\overline{\D}^{\,2}$, the polynomial $Q_r$
is nonvanishing on $\overline{\D}^{\,2}$.
Moreover, by \eqref{eq:P-Q-inequality},
\[
|P_r(u,v)|\leq |Q_r(u,v)|,
\quad (u,v)\in\overline{\D}^{\,2}.
\]
On the distinguished boundary $\T^2$ of the bidisc,
the reflection identity gives
\[
|P_r^\sim(u,v)|
=
|P_r(u,v)|
\leq |Q_r(u,v)|.
\]
Therefore,
\[
\left|\frac{P_r^\sim(u,v)}{Q_r(u,v)}\right|
\leq 1,
\quad (u,v)\in\T^2.
\]
The rational function $P_r^\sim/Q_r$ is holomorphic
in a neighbourhood of $\overline{\D}^{\,2}$.
Applying the maximum modulus principle successively
in each variable, we obtain
\[
\left|\frac{P_r^\sim(u,v)}{Q_r(u,v)}\right|
\leq 1,
\quad (u,v)\in\overline{\D}^{\,2}.
\]
Letting $r\to 1^{-}$, and using the coefficientwise
convergence of the polynomials involved, we obtain
\[
\left|\frac{P^\sim(u,v)}{Q(u,v)}\right|
\leq 1,
\quad (u,v)\in\D^2.
\]
Here the quotient is well defined because $Q$ is
nonvanishing on $\D^2$.
Define
\[
F(u,v)=\frac{P^\sim(u,v)}{Q(u,v)}.
\]
Then $F$ is holomorphic on $\D^2$ and satisfies
$|F|\leq 1$.
Since
\[
P^\sim(u,v)
=
\bar t-\bar x_{23}u-\bar x_{13}v+\bar x_3uv
\]
and $Q(0,0)=1$, we have
\(
F(0,0)=\bar t.
\)
By hypothesis, $|t|=1$, and hence
\(
|F(0,0)|=1.
\)
The maximum modulus principle now implies that $F$
is constant. Thus
\(
P^\sim=\bar tQ.
\)
Reflecting both sides and using the involutive property
of the reflection operation, we obtain
\(
P=tQ^\sim.
\)
Since
\(
Q^\sim(u,v)
=
\bar x_{12}-\bar x_2u-\bar x_1v+uv,
\)
comparison of coefficients in the identity
$P=tQ^\sim$ yields
\(
x_3=t\bar x_{12},
x_{13}=t\bar x_2,
x_{23}=t\bar x_1.
\)
Finally, since $|t|=1$, these identities are equivalent
to
\(
x_1=t\bar x_{23},
x_2=t\bar x_{13},
x_{12}=t\bar x_3.
\)
This establishes \eqref{eq:complementary-reflection}.
\end{proof}

We next establish a converse to the preceding reflection
lemma. In particular, we show that the reflection identities,
together with the stability of the polynomial $Q$, completely
characterize the extremal set of the highest-order coordinate.
Let
\[
K=\{\mathbf{x}\in\Gamma_E:|t|=1\}.
\]
We shall subsequently prove that $K$ is precisely the
distinguished boundary of $\G$.

\begin{prop}\label{prop:extremal-parametrization}
Let
\(
\textbf{x}=(x_1,x_2,x_3,x_{12},x_{13},x_{23},t)
\in\mathbb C^7.
\)
Then the following conditions are equivalent.
\begin{enumerate}
\item[(i)] $\mathbf{x}\in K$.

\item[(ii)] $|t|=1$, the polynomial
\(
Q(u,v)=1-x_1u-x_2v+x_{12}uv
\)
is nonvanishing on $\D^2$, and
\(
P=tQ^\sim.
\)

\item[(iii)] $|t|=1$, the polynomial $Q$ is
nonvanishing on $\D^2$, and
\(
x_3=t\bar x_{12}
x_{13}=t\bar x_2,
x_{23}=t\bar x_1.
\)
\end{enumerate}
\end{prop}

\begin{proof}
The implication (i)$\Rightarrow$(ii) follows from
Lemmas \ref{lem:QP-characterization} and
\ref{reflection}.
The equivalence of (ii) and (iii) follows immediately
by comparing coefficients.
It remains to prove (ii)$\Rightarrow$(i).
Suppose that $Q$ is nonvanishing on $\D^2$,
$|t|=1$, and $P=tQ^\sim$.
For $0<r<1$, define
\(
Q_r(u,v)=Q(ru,rv).
\)
Then $Q_r$ is nonvanishing on
$\overline{\D}^{\,2}$.
On $\T^2$, we have
\[
|Q_r^\sim(u,v)|=|Q_r(u,v)|.
\]
The maximum modulus principle therefore implies that
\[
\left|\frac{Q_r^\sim(u,v)}{Q_r(u,v)}\right|
\leq 1,
\quad (u,v)\in\overline{\D}^{\,2}.
\]
Letting $r\to1^{-}$, we obtain
\[
\left|\frac{Q^\sim(u,v)}{Q(u,v)}\right|
\leq 1,
\quad (u,v)\in\D^2.
\]
Since $P=tQ^\sim$ and $|t|=1$, it follows that
\[
\left|\frac{P(u,v)}{Q(u,v)}\right|\leq 1
\]
on $\D^2$.
By Lemma \ref{lem:QP-characterization}, we conclude
that $\mathbf{x}\in\Gamma_E$. Together with $|t|=1$, this
gives $\mathbf{x}\in K$.
\end{proof}
The preceding proposition provides a particularly useful
parametrization of $K$ in terms of the closed tetrablock.
Recall that the closed tetrablock is given by
\[
\overline{\mathbb E}
=
\left\{
(a,b,c)\in\mathbb C^3:
1-au-bv+cuv\neq0
\text{ for all }(u,v)\in\D^2
\right\}.
\]
Thus the extremal set of the seven-dimensional generalized
tetrablock is determined by a point of the closed tetrablock
and a unimodular scalar.

\begin{cor}\label{cor:boundary-homeomorphism}
The map
\[
\begin{aligned}
\Psi:\overline{\mathbb E}\times\T&\longrightarrow K,\\
((a,b,c),\tau)&\longmapsto
(a,b,\tau\bar c,c,\tau\bar b,\tau\bar a,\tau)
\end{aligned}
\]
is a homeomorphism.
In particular,
\(
K\cong\overline{\mathbb E}\times\T.
\)
\end{cor}

\begin{proof}
By Proposition \ref{prop:extremal-parametrization},
the map $\Psi$ is well defined and surjective.
It is injective because the coordinates $x_1,x_2,x_{12}$
and $t$ uniquely determine the remaining coordinates
of a point of $K$.
Both $\Psi$ and its inverse
\[
\Psi^{-1}(\textbf{x})=((x_1,x_2,x_{12}),t)
\]
are continuous. Hence $\Psi$ is a homeomorphism.
\end{proof}

\subsection{Analytic discs attached to the extremal set}

Although the preceding results provide an explicit
description of the extremal set $K$, they do not yet
establish that $K$ is a boundary for the uniform algebra
$A(\G)$.
To prove this assertion, we construct, through every point
of $\G$, an analytic disc whose boundary is contained in
$K$. The construction is based on a simultaneous
reflection perturbation of the polynomials $Q$ and $P$.
A remarkable feature of this construction is that the
highest-order coordinate of the resulting analytic disc
is a conformal automorphism of the unit disc. Thus the
construction also provides a distinguished family of
complex geodesics in $\G$.

\begin{thm}\label{disc}
For every $\mathbf{x}\in\G$, there exists a continuous map
\(
f_{\textbf{x}}:\overline{\D}\longrightarrow\Gamma_E
\)
which is holomorphic on $\D$ and satisfies the following
properties:
\begin{enumerate}
\item[(i)] $f_{\textbf{x}}(0)=\textbf{x}$;

\item[(ii)] $f_{\textbf{x}}(\D)\subseteq\G$;

\item[(iii)] $f_{\textbf{x}}(\T)\subseteq K$;

\item[(iv)] the highest-order coordinate of $f_{\textbf{x}}$ is
given by
\[
t(f_{\textbf{x}}(\lambda))
=
\frac{t+\lambda}{1+\lambda\bar t},
\quad \lambda\in\overline{\D}.
\]
\end{enumerate}
More explicitly,
\begin{equation}\label{eq:disc-explicit}
f_{\textbf{x}}(\lambda)
=
\left(
\frac{x_J+\lambda\overline{x_{I\setminus J}}}
{1+\lambda\bar t}
\right)_{\varnothing\neq J\subseteq I},
\end{equation}
where we use the convention $x_{\varnothing}=1$.
\end{thm}

\begin{proof}
Fix $\mathbf{x}\in\G$ and write
\[
R_{\mathbf{x}}(u,v,z_3)=Q(u,v)-z_3P(u,v).
\]
By Lemma \ref{lem:QP-characterization}, $Q$ is
nonvanishing on $\overline{\D}^{\,2}$ and
\[
|P(u,v)|<|Q(u,v)|,
\quad (u,v)\in\overline{\D}^{\,2}.
\]
Furthermore, by the coordinate estimates established
in Proposition \ref{radial}, we have $|t|<1$.
For $\lambda\in\overline{\D}$, define
\begin{equation}\label{eq:Qlambda}
Q_\lambda
=
\frac{Q+\lambda P^\sim}{1+\lambda\bar t}
\end{equation}
and
\begin{equation}\label{eq:Plambda}
P_\lambda
=
\frac{P+\lambda Q^\sim}{1+\lambda\bar t}.
\end{equation}
Since $|t|<1$, we have
\[
|1+\lambda\bar t|\geq 1-|t|>0
\]
for every $\lambda\in\overline{\D}$. Hence these
expressions are well defined.
We first show that $Q_\lambda$ is nonvanishing on
$\overline{\D}^{\,2}$.
On $\T^2$, the reflection identity yields
\[
|P^\sim(u,v)|=|P(u,v)|<|Q(u,v)|.
\]
Since $Q$ is nonvanishing on the closed bidisc,
the maximum modulus principle implies that
\[
\rho:=
\sup_{(u,v)\in\overline{\D}^{\,2}}
\left|\frac{P^\sim(u,v)}{Q(u,v)}\right|<1.
\]
Consequently, for every $\lambda\in\overline{\D}$
and every $(u,v)\in\overline{\D}^{\,2}$,
\[
\left|\lambda\frac{P^\sim(u,v)}{Q(u,v)}\right|
\leq\rho<1.
\]
It follows that
\[
Q+\lambda P^\sim
=
Q\left(1+\lambda\frac{P^\sim}{Q}\right)
\]
is nonvanishing on $\overline{\D}^{\,2}$.
Therefore $Q_\lambda$ is nonvanishing there.
We next investigate the quotient $P_\lambda/Q_\lambda$.
For $(u,v)\in\T^2$, we have
\[
P^\sim(u,v)=uv\overline{P(u,v)}
\quad \text{
and}\quad
Q^\sim(u,v)=uv\overline{Q(u,v)}.
\]
Consequently,
\(
P^\sim\overline Q=Q^\sim\overline P
\)
on $\T^2$.
Expanding the squared moduli and cancelling the
cross terms, we obtain
\begin{align}
&|Q+\lambda P^\sim|^2
-|P+\lambda Q^\sim|^2 \notag\\
&\qquad=
|Q|^2-|P|^2
+|\lambda|^2(|P^\sim|^2-|Q^\sim|^2)
\notag\\
&\qquad=
(1-|\lambda|^2)(|Q|^2-|P|^2).
\label{eq:disc-energy-identity}
\end{align}
Suppose first that $|\lambda|<1$. Since
$|Q|^2-|P|^2>0$ on $\T^2$, the identity
\eqref{eq:disc-energy-identity} gives
\[
|P+\lambda Q^\sim|
<
|Q+\lambda P^\sim|
\]
on $\T^2$.
Therefore,
\(
\left|\frac{P_\lambda}{Q_\lambda}\right|<1
\)
on $\T^2$. By compactness and the maximum modulus
principle,
\(
\sup_{\overline{\D}^{\,2}}
\left|\frac{P_\lambda}{Q_\lambda}\right|<1.
\)
It follows from Lemma \ref{lem:QP-characterization}
that the polynomial
\[
R_\lambda(u,v,z_3)
=
Q_\lambda(u,v)-z_3P_\lambda(u,v)
\]
is nonvanishing on $\overline{\D}^{\,3}$.
Now suppose that $|\lambda|=1$. In this case,
\eqref{eq:disc-energy-identity} gives
\[
|P+\lambda Q^\sim|
=
|Q+\lambda P^\sim|
\]
on $\T^2$. Thus
\(
\left|\frac{P_\lambda}{Q_\lambda}\right|=1
\)
on $\T^2$.
Applying the maximum modulus principle once again,
we obtain
\(
\left|\frac{P_\lambda}{Q_\lambda}\right|
\leq 1
\)
on $\D^2$. Therefore $R_\lambda$ is nonvanishing
on $\D^3$.
Notice that the constant coefficient of
$Q+\lambda P^\sim$ is $1+\lambda\bar t$.
Consequently, the constant coefficient of
$Q_\lambda$ is one. Hence $R_\lambda$ has the
normalized form of a polynomial associated with
a point of $\mathbb C^7$.
Let $f_{\textbf{x}}(\lambda)$ denote this point. The preceding
arguments show that
\[
f_{\textbf{x}}(\lambda)\in\G,\quad |\lambda|<1,
\quad\text{
and}\quad
f_{\textbf{x}}(\lambda)\in\Gamma_E,\quad |\lambda|=1.
\]
By comparing coefficients in \eqref{eq:Qlambda}
and \eqref{eq:Plambda}, we obtain
\[
(f_{\textbf{x}}(\lambda))_J
=
\frac{x_J+\lambda\overline{x_{I\setminus J}}}
{1+\lambda\bar t}
\]
for every nonempty subset $J$ of $I$.
In particular,
\(
t(f_{\textbf{x}}(\lambda))
=
\frac{t+\lambda}{1+\lambda\bar t}.
\)
The explicit formula shows that $f_{\textbf{x}}$ is holomorphic
on a neighbourhood of $\overline{\D}$ and that
$f_{\textbf{x}}(0)=\textbf{x}$.
Finally, the function
\(
\varphi_t(\lambda)=\frac{t+\lambda}{1+\bar t\lambda}
\)
is an automorphism of $\D$. Indeed,
\[
1-|\varphi_t(\lambda)|^2
=
\frac{(1-|t|^2)(1-|\lambda|^2)}
{|1+\bar t\lambda|^2}.
\]
Consequently,
\(
|t(f_{\textbf{x}}(\lambda))|=1, \lambda\in\T.
\)
Thus $f_{\textbf{x}}(\T)\subseteq K$, completing the proof.
\end{proof}

The analytic discs constructed in Theorem \ref{disc}
have several additional properties. In particular, they
provide rational inner functions on the bidisc at their
boundary points. This observation connects the geometry
of $\G$ with the function theory of rational inner
functions in two variables.

\begin{cor}\label{cor:rational-inner}
Let $\mathbf{x}\in\G$ and let $f_{\textbf{x}}$ be the analytic disc
constructed in Theorem \ref{disc}. For every
$\lambda\in\T$, the rational function
\[
F_\lambda(u,v)
=
\frac{P_\lambda(u,v)}{Q_\lambda(u,v)}
\]
is holomorphic in a neighbourhood of
$\overline{\D}^{\,2}$ and satisfies
\[
|F_\lambda(u,v)|=1,
\quad (u,v)\in\T^2.
\]
Moreover,
\[
F_\lambda
=
t(f_{\textbf{x}}(\lambda))
\frac{Q_\lambda^\sim}{Q_\lambda}.
\]
\end{cor}

\begin{proof}
The proof of Theorem \ref{disc} shows that
$Q_\lambda$ is nonvanishing on the closed bidisc
and that
\(
|P_\lambda|=|Q_\lambda|
\)
on $\T^2$ whenever $|\lambda|=1$.
Since $f_{\textbf{x}}(\lambda)\in K$, Lemma \ref{reflection}
also gives
\(
P_\lambda=t(f_{\textbf{x}}(\lambda))Q_\lambda^\sim.
\)
Dividing by $Q_\lambda$ establishes the desired
representation.
\end{proof}

\subsection{Characterization of the Shilov boundary}

We are now in a position to identify the distinguished
boundary of $\G$.
Let
\(
A(\G)=C(\Gamma_E)\cap\mathcal O(\G),
\)
equipped with the supremum norm
\[
\|F\|_{\Gamma_E}
=
\sup_{\mathbf{x}\in\Gamma_E}|F(\textbf{x})|.
\]
Recall that a closed subset $B$ of $\Gamma_E$ is called
a closed boundary for $A(\G)$ if
\[
\|F\|_{\Gamma_E}
=
\sup_{\mathbf{x}\in B}|F(\textbf{x})|
\]
for every $F\in A(\G)$. The Shilov boundary is the
smallest closed boundary for this uniform algebra.
We first use the analytic discs constructed in
Theorem \ref{disc} to show that $K$ is a closed
boundary. We subsequently prove that no proper closed
subset of $K$ can be a boundary by constructing an
explicit polynomial peak function at each point of
$K$.

\begin{thm}\label{boundary}
The Shilov boundary of $A(\G)$ is given by
\begin{equation}\label{eq:Shilov-boundary}
b\G
=
K
=
\{\mathbf{x}\in\Gamma_E:|t|=1\}.
\end{equation}
Equivalently,
\[
b\G
=
\left\{
\begin{aligned}
\mathbf{x}\in\mathbb C^7:\;& |t|=1,\quad
(x_1,x_2,x_{12})\in\overline{\mathbb E},\\
&x_J=t\overline{x_{I\setminus J}}
\quad(\varnothing\neq J\subsetneq I)
\end{aligned}
\right\}.
\]
Furthermore, every point of $b\G$ is a polynomial
peak point for $\Gamma_E$.
\end{thm}

\begin{proof}
Since $\Gamma_E$ is compact and the coordinate
function $t$ is continuous, the set
\[
K=\{\mathbf{x}\in\Gamma_E:|t|=1\}
\]
is compact.
Let $F\in A(\G)$ and fix $\mathbf{x}\in\G$.
By Theorem \ref{disc}, there exists a continuous
map
\(
f_{\textbf{x}}:\overline{\D}\longrightarrow\Gamma_E
\)
which is holomorphic on $\D$ and satisfies
\[
f_{\textbf{x}}(0)=\textbf{x},\quad f_{\textbf{x}}(\D)\subseteq\G,
\quad f_{\textbf{x}}(\T)\subseteq K.
\]
The function $F\circ f_{\textbf{x}}$ belongs to the disc
algebra $A(\D)$. Therefore, by the maximum
modulus principle,
\begin{align*}
|F(x)|
&=|(F\circ f_{\textbf{x}})(0)|\\
&\leq\max_{\lambda\in\T}
|(F\circ f_{\textbf{x}})(\lambda)|\\
&\leq\max_{\textbf{y}\in K}|F(\textbf{y})|.
\end{align*}
Since $\mathbf{x}\in\G$ was arbitrary and $\G$ is dense
in $\Gamma_E$, continuity of $F$ gives
\[
\max_{\mathbf{x}\in\Gamma_E}|F(\textbf{x})|
\leq\max_{y\in K}|F(\textbf{y})|.
\]
The reverse inequality follows from
$K\subseteq\Gamma_E$.
Consequently,
\begin{equation}\label{eq:boundary-norm}
\|F\|_{\Gamma_E}=\|F\|_{K}.
\end{equation}
Thus $K$ is a closed boundary for $A(\G)$.
Fix
\(
\textbf{a}=(a_1,a_2,a_3,a_{12},a_{13},a_{23},\tau)
\in K.
\)
Then $|\tau|=1$.
Define the polynomial
\(
s(\textbf{x})=\bar\tau t.
\)
For $\mathbf{x}\in K$, we have $|s(\textbf{x})|=1$.
Consider the polynomial
\begin{equation}\label{eq:peak-auxiliary}
g_{\textbf{a}}(\textbf{x})
=
\sum_{j=1}^3
(x_j-a_j)
\left(
\bar\tau x_{I\setminus\{j\}}
-s(\textbf{x})\bar a_j
\right).
\end{equation}
For every $\mathbf{x}\in K$, Lemma \ref{reflection}
gives
\(
x_{I\setminus\{j\}}=t\bar x_j.
\)
Consequently,
\begin{align*}
g_{\textbf a}(\textbf{x})
&=
\sum_{j=1}^3
(x_j-a_j)
\left(
\bar\tau t\bar x_j
-s(\textbf{x})\bar a_j
\right)\\
&=
s(\textbf{x})\sum_{j=1}^3
(x_j-a_j)(\bar x_j-\bar a_j)\\
&=
s(\textbf{x})\sum_{j=1}^3|x_j-a_j|^2.
\end{align*}
Write
\(
d_{\textbf{a}}(\textbf{x})=\sum_{j=1}^3|x_j-a_j|^2.
\)
Then
\begin{equation}\label{eq:g-peak-identity}
g_{\textbf{a}}(\textbf{x})=s(\textbf{x})d_{\textbf{a}}(\textbf{x}),
\quad \mathbf{x}\in K.
\end{equation}
By the coordinate estimates on $\Gamma_E$,
\[
|x_j|\leq1,\quad |a_j|\leq1,
\quad j=1,2,3.
\]
It follows that
\(
0\leq d_{\textbf{a}}(\textbf{x})\leq12.
\)
Choose a real number $\epsilon$ satisfying
\(
0<\epsilon<\frac{1}{12},
\)
and define
\[
p_{\textbf{a}}(\textbf{x})=
\frac{1+s(\textbf{x})-\epsilon g_{\textbf{a}}(\textbf{x})}2.
\]
For every $\mathbf{x}\in K$, the identity
\eqref{eq:g-peak-identity} gives
\[
p_{\textbf{a}}(\textbf{x})=
\frac{1+s(\textbf{x})(1-\epsilon d_{\textbf{a}}(\textbf{x}))}{2}.
\]
Since $|s(\textbf{x})|=1$ and
$0<1-\epsilon d_{\textbf{a}}(\textbf{x})\leq1$, we obtain
\begin{align*}
|p_{\textbf{a}}(\textbf{x})|
&\leq
\frac{1+|1-\epsilon d_{\textbf{a}}(\textbf{x})|}{2}\\
&=
1-\frac{\epsilon}{2}d_{\textbf{a}}(\textbf{x})\\
&\leq1.
\end{align*}
Moreover, if $|p_{\textbf{a}}(\textbf{x})|=1$, then necessarily
$d_{\textbf{a}}(\textbf{x})=0$. Thus
\(
x_j=a_j,j=1,2,3.
\)
In this case,
\[
p_{\textbf{a}}(\textbf{x})=\frac{1+s(\textbf{x})}2.
\]
Since $|s(\textbf{x})|=1$, the equality $|p_{\textbf{a}}(\textbf{x})|=1$
implies that $s(\textbf{x})=1$. Therefore $t=\tau$.
The reflection identities for complementary coordinates yield
\[
x_{I\setminus\{j\}}
=
t\overline{x_j}
=
\tau\overline{a_j}
=
a_{I\setminus\{j\}},
\qquad j=1,2,3.
\]
Consequently, $\mathbf{x}=\mathbf{a}$.

Conversely, $s(\textbf{a})=1$ and $g_{\textbf{a}}(\textbf{a})=0$, so
$p_{\textbf{a}}(\textbf{a})=1$.
We have therefore established that
\[
p_{\textbf{a}}(\textbf{a})=1,\quad
|p_{\textbf{a}}(\textbf{x})|<1,\quad \mathbf{x}\in K\setminus\{\mathbf{a}\}.
\]
Since $K$ is a closed boundary for $A(\G)$,
equation \eqref{eq:boundary-norm} gives
\[
|p_{\textbf{a}}(\textbf{x})|\leq1,\quad \mathbf{x}\in\Gamma_E.
\]
To obtain strict inequality at every point of
$\Gamma_E\setminus K$, define
\begin{equation}\label{eq:peak-polynomial}
q_{\textbf{a}}(\textbf{x})=p_{\textbf{a}}(\textbf{x})\frac{1+s(\textbf{x})}2.
\end{equation}
Clearly, $q_{\textbf{a}}$ is a polynomial and $q_{\textbf{a}}(\textbf{a})=1$.
If $\mathbf{x}\in K\setminus\{a\}$, then
\(
|q_{\textbf{a}}(x)|
\leq |p_{\textbf{a}}(\textbf{x})|<1.
\)
If $\mathbf{x}\in\Gamma_E\setminus K$, then $|t|<1$.
Therefore $|s(\textbf{x})|<1$, and hence
\[
\left|\frac{1+s(\textbf{x})}2\right|
\leq\frac{1+|s(\textbf{x})|}{2}<1.
\]
Since $|p_{\textbf{a}}(\textbf{x})|\leq1$, we obtain
\(
|q_{\textbf{a}}(\textbf{x})|<1.
\)
Thus
\[
q_{\textbf{a}}(\mathbf{a})=1,\quad
|q_{\textbf{a}}(\textbf{x})|<1
\quad\text{for every }\mathbf{x}\in\Gamma_E\setminus\{a\}.
\]
This proves that $\mathbf{a}$ is a polynomial peak point
for $\Gamma_E$.
Let $B$ be any closed boundary for $A(\G)$.
Fix $\mathbf{a}\in K$ and consider the polynomial
$q_{\textbf{a}}$ constructed above.
Suppose that $a\notin B$. Since $B$ is compact
and $|q_{\textbf{a}}(\textbf{x})|<1$ for every $\textbf{x}\neq \mathbf{a}$, we have
\(
\max_{\mathbf{x}\in B}|q_{\textbf{a}}(\textbf{x})|<1.
\)
On the other hand,
\(
\max_{\mathbf{x}\in\Gamma_E}|q_{\textbf{a}}(\textbf{x})|=1.
\)
This contradicts the assumption that $B$ is a
closed boundary.
Consequently, $\mathbf{a}\in B$. Since $\mathbf{a}\in K$ was
arbitrary, we obtain $K\subseteq B$.
Thus $K$ is contained in every closed boundary
for $A(\G)$. Together with Step 1, this proves
that $K$ is the Shilov boundary of $A(\G)$.
The equivalent coordinate description follows
from Proposition \ref{prop:extremal-parametrization}.
\end{proof}
The preceding theorem shows that the distinguished
boundary is considerably smaller than the topological
boundary of $\G$. It also establishes that the
distinguished boundary is a norming set not only for
the uniform algebra $A(\G)$ but also for matrix-valued
holomorphic functions. This observation is useful in
the study of spectral sets and complete spectral sets
associated with $\Gamma_E$.

\begin{cor}\label{cor:matrix-boundary}
For every positive integer $m$ and every
$F\in M_m(A(\G))$, we have
\[
\sup_{\mathbf{x}\in\Gamma_E}\|F(\mathbf{x})\|
=
\sup_{\mathbf{x}\in b\G}\|F(\mathbf{x})\|.
\]
In particular, for every polynomial $p$ in seven
variables,
\[
\sup_{\mathbf{x}\in\Gamma_E}|p(\mathbf{x})|
=
\sup_{\mathbf{x}\in b\G}|p(\mathbf{x})|.
\]
\end{cor}

\begin{proof}
Fix unit vectors $\xi,\eta\in\mathbb C^m$.
The scalar-valued function
\[
x\longmapsto\eta^*F(\mathbf{x})\xi
\]
belongs to $A(\G)$.
By Theorem \ref{boundary}, we have
\[
|\eta^*F(\mathbf{x})\xi|
\leq
\sup_{\mathbf{y}\in b\G}|\eta^*F(\mathbf{y})\xi|
\leq
\sup_{\mathbf{y}\in b\G}\|F(\mathbf{y})\|
\]
for every $\mathbf{x}\in\Gamma_E$.
Taking the supremum over all unit vectors
$\xi,\eta$ gives
\[
\|F(\mathbf{x})\|
\leq\sup_{\mathbf{y}\in b\G}\|F(\mathbf{x})\|.
\]
Taking the supremum over $\mathbf{x}\in\Gamma_E$ proves
one inequality. The reverse inequality follows
from $b\G\subseteq\Gamma_E$.
\end{proof}

\subsection{Examples of distinguished boundary points}
We conclude this section by presenting several explicit
examples that illustrate the algebraic structure of the
distinguished boundary. In particular, these examples
demonstrate the diversity of algebraic configurations
that can arise among its points.
\begin{ex}\label{ex:diagonal-boundary}
Let $\zeta=(\zeta_1,\zeta_2,\zeta_3)\in\T^3$.
For every nonempty subset $J$ of $I$, define
\[
x_J=\prod_{j\in J}\zeta_j.
\]
Then
\(\textbf{x}=
(\zeta_1,\zeta_2,\zeta_3,
\zeta_1\zeta_2,\zeta_1\zeta_3,
\zeta_2\zeta_3,\zeta_1\zeta_2\zeta_3)
\)
belongs to $b\G$.
Indeed,
\[
R_{\mathbf{x}}(z_1,z_2,z_3)
=
\prod_{j=1}^3(1-\zeta_jz_j),
\]
which is nonvanishing on $\D^3$. Moreover,
\(
|t|=|\zeta_1\zeta_2\zeta_3|=1.
\)
The assertion follows from Theorem \ref{boundary}.
\end{ex}
The preceding example arises from diagonal unitary
matrices. The distinguished boundary, however, is not
exhausted by such multiplicatively generated points.
\begin{ex}\label{ex:central-boundary}
For every $\tau\in\T$, the point
\(
\textbf{x}=(0,0,0,0,0,0,\tau)
\)
belongs to $b\G$.
Indeed, the corresponding polynomial is
\[
R_{\mathbf{x}}(z_1,z_2,z_3)=1-\tau z_1z_2z_3,
\]
which is nonvanishing on $\D^3$.
Since $|t|=1$, Theorem \ref{boundary} gives
$\mathbf{x}\in b\G$.
Notice that this point cannot be represented in the
multiplicative form appearing in Example
\ref{ex:diagonal-boundary}.
\end{ex}
The parametrization obtained in Corollary
\ref{cor:boundary-homeomorphism} also allows us to
construct families of distinguished boundary points
depending continuously on parameters in the closed
unit disc.
\begin{ex}\label{ex:boundary-family}
Let $a\in\overline{\D}$ and $\tau\in\T$.
Then
\(
\textbf{x}=(a,0,0,0,0,\tau\bar a,\tau)
\)
belongs to $b\G$.
Indeed,
\[
Q(u,v)=1-au
\]
is nonvanishing on $\D^2$, and
\[
P(u,v)=\tau uv-\tau\bar a v
=\tau Q^\sim(u,v).
\]
The assertion follows from Proposition
\ref{prop:extremal-parametrization}.
\end{ex}

\begin{rem}
The homeomorphism
\[
b\G\cong\overline{\mathbb E}\times\T
\]
provides a concrete description of the distinguished
boundary in terms of a lower-dimensional domain.
This description will be particularly useful in the
construction of boundary measures, the study of
Hardy spaces on $\G$, and the derivation of
Brown--Halmos-type identities for Toeplitz operators.
In particular, the complementary-coordinate identities
on $b\G$ imply the multiplication-operator relations
\[
M_{x_J}
=
M_{x_{I\setminus J}}^*M_t
\]
on the boundary $L^2$-space, for every nonempty
proper subset $J$ of $I$.
\end{rem}

\section{The Lempert function and holomorphic retracts}
\label{sec:Lempert}
For background on intrinsic distances and the Lempert theorem, we refer to \cite{JP,Lempert}.

The geometric properties of $\G$ established in the
preceding sections, particularly its weighted
circular structure and the existence of analytic
discs attached to its distinguished boundary,
naturally lead to the study of its intrinsic
complex-geometric invariants.
A fundamental problem in the function theory of
domains in several complex variables is to
determine whether the Carath\'eodory distance
coincides with the Lempert function. The celebrated
theorem of Lempert establishes this equality for
bounded convex domains. However, convexity is not
necessary for such an equality, as demonstrated by
certain nonconvex domains arising in multivariable
operator theory and the theory of structured
singular values.
In the present setting, the distinguished-boundary
geometry of $\G$ does not, by itself, guarantee
the validity of the Lempert theorem. We investigate
this question by identifying a lower-dimensional
domain that is embedded in $\G$ as a holomorphic
retract.
More precisely, we show that the symmetrized
tridisc is a holomorphic retract of $\G$.
This observation allows us to transfer certain
obstructions concerning the intrinsic geometry
of the symmetrized tridisc to the domain $\G$.
Despite the failure of the global Lempert equality,
we shall also identify several explicit complex
geodesics in $\G$.
\subsection{Intrinsic distances and the Lempert function}
Let $U$ be a domain in $\mathbb C^n$.
We denote by $\rho$ the Poincar\'e distance
on the unit disc $\D$, normalized by
\[
\rho(\lambda,\mu)
=
\tanh^{-1}
\left|
\frac{\lambda-\mu}
     {1-\overline{\mu}\lambda}
\right|,
\qquad \lambda,\mu\in\D.
\]
The Carath\'eodory pseudodistance on $U$ is
defined by
\[
c_U(\textbf{x},\textbf{y})
=
\sup\left\{
\rho\big(F(\textbf{x}),F(\textbf{y})\big):
F\in\mathcal O(U,\D)
\right\}.
\]

The Lempert function on $U$ is defined by
\[
\ell_U(\textbf{x},\textbf{y})
=
\inf\left\{
\rho(\lambda,\mu):
\begin{array}{l}
f\in\mathcal O(\D,U),\\
f(\lambda)=\textbf{x},\\
f(\mu)=\textbf{y}
\end{array}
\right\}.
\]
By composing an admissible analytic disc with
an automorphism of $\D$, the preceding definition
can equivalently be written as
\[
\ell_U(\textbf{x},\textbf{y})
=
\inf\left\{
\rho(0,\lambda):
\begin{array}{l}
f\in\mathcal O(\D,U),\\
f(0)=\textbf{x},\\
f(\lambda)=\textbf{y}
\end{array}
\right\}.
\]
The Kobayashi pseudodistance $k_U$ is obtained
from the Lempert function by allowing finite
chains of analytic discs. More precisely,
\[
k_U(\textbf{x},\textbf{y})
=
\inf
\left\{
\sum_{j=1}^{N}
\ell_U(\textbf{x}_{j-1},\textbf{x}_j)
\right\},
\]
where the infimum is taken over all finite
chains
\[
\textbf{x}=\textbf{x}_0,\textbf{x}_1,
\ldots,\textbf{x}_N=\textbf{y}
\]
of points in $U$.
These intrinsic quantities satisfy
\begin{equation}\label{eq:intrinsic-inequalities}
c_U(\textbf{x},\textbf{y})
\leq
k_U(\textbf{x},\textbf{y})
\leq
\ell_U(\textbf{x},\textbf{y}).
\end{equation}
Furthermore, they are contractive with respect
to holomorphic mappings. Thus, if $U$ and $W$
are domains and $F\in\mathcal O(U,W)$, then
\[
\delta_W\big(F(\textbf{x}),F(\textbf{y})\big)
\leq
\delta_U(\textbf{x},\textbf{y}),
\]
where $\delta$ denotes any one of $c$, $k$ or
$\ell$.
Since $\G$ is bounded, its Carath\'eodory and
Kobayashi pseudodistances are genuine distances.
\subsection{Holomorphic retracts and intrinsic geometry}
Before establishing the existence of a
holomorphic retract of $\G$, we recall a
general observation concerning the behaviour
of intrinsic distances under holomorphic
retractions.
A holomorphic retract is particularly useful
in studying the intrinsic geometry of a
domain, because the intrinsic quantities of
the ambient domain agree exactly with those
of the retract when restricted to the embedded
copy of the smaller domain.
The following lemma makes this observation
precise.
\begin{lem}\label{lem:retract-invariants}
Let $U$ and $W$ be domains in complex Euclidean
spaces. Suppose that there exist holomorphic
mappings
\[
j:W\longrightarrow U,
\qquad
r:U\longrightarrow W
\]
such that
\(
r\circ j=\operatorname{id}_W.
\)
Then, for every $\textbf{s},\textbf{w}\in W$,
\[
c_U\big(j(\textbf{s}),j(\textbf{w})\big)
=
c_W(\textbf{s},\textbf{w}),
\quad
k_U\big(j(\textbf{s}),j(\textbf{w})\big)
=
k_W(\textbf{s},\textbf{w}),
\quad\text{
and}
\quad
\ell_U\big(j(\textbf{s}),j(\textbf{w})\big)
=
\ell_W(\textbf{s},\textbf{w}).
\]
In particular, if the equality $c_U=\ell_U$
holds throughout $U$, then the equality
$c_W=\ell_W$ holds throughout $W$.
\end{lem}

\begin{proof}
Let $\delta$ denote any one of the three
intrinsic quantities $c$, $k$ and $\ell$.
Since $j:W\to U$ is holomorphic, contractivity
gives
\[
\delta_U\big(j(\textbf{s}),j(\textbf{w})\big)
\leq
\delta_W(\textbf{s},\textbf{w}).
\]
On the other hand, since $r:U\to W$ is
holomorphic, we have
\begin{align*}
\delta_W(\textbf{s},\textbf{w})
&=
\delta_W\big(r(j(\textbf{s})),
             r(j(\textbf{w}))\big)\\
&\leq
\delta_U\big(j(\textbf{s}),j(\textbf{w})\big).
\end{align*}
Combining the two inequalities yields
\(
\delta_U\big(j(\textbf{s}),j(\textbf{w})\big)
=
\delta_W(\textbf{s},\textbf{w}).
\)
Applying this argument separately to $c$, $k$
and $\ell$ proves the three asserted identities.
Finally, if $c_U=\ell_U$, then
\begin{align*}
c_W(\textbf{s},\textbf{w})
&=
c_U\big(j(\textbf{s}),j(\textbf{w})\big)\\
&=
\ell_U\big(j(\textbf{s}),j(\textbf{w})\big)\\
&=
\ell_W(\textbf{s},\textbf{w}),
\end{align*}
which completes the proof.
\end{proof}

\subsection{The symmetrized tridisc as a holomorphic retract}
Recall that the symmetrized tridisc is the domain
\[
G_3
=
\left\{
\big(a_1+a_2+a_3,\,
a_1a_2+a_1a_3+a_2a_3,\,
a_1a_2a_3\big):
a_1,a_2,a_3\in\D
\right\}.
\]
Equivalently, a point
$\textbf{s}=(s_1,s_2,s_3)\in\mathbb C^3$
belongs to $G_3$ if and only if the polynomial
\[
q_{\textbf{s}}(z)
=
1-s_1z+s_2z^2-s_3z^3
\]
has no zeros in $\overline{\D}$.
The defining polynomial of $\G$ is
multiaffine in the three variables
$z_1,z_2,z_3$. Consequently, restricting
this polynomial to the diagonal
$z_1=z_2=z_3$ produces a polynomial of
degree at most three.
Conversely, the construction of a holomorphic embedding of $G_3$
into $\G$ is motivated by the symmetric multiaffine
polarization of univariate polynomials of degree at
most three.
The preservation of stability under this
polarization is ensured by the
Grace--Walsh--Szeg\H{o} coincidence theorem.
These observations lead to the following
principal result.

\begin{thm}\label{thm:retract}
Define the mappings
\(
r:\G\longrightarrow G_3
\)
and
\(
j:G_3\longrightarrow\G
\)
by
\begin{equation}\label{eq:retraction-map}
r(\textbf{x})
=
\left(
x_1+x_2+x_3,\,
x_{12}+x_{13}+x_{23},\,
t
\right)
\end{equation}
and
\begin{equation}\label{eq:embedding-map}
j(\textbf{s})_J
=
\frac{s_{|J|}}{\binom{3}{|J|}},
\qquad
\varnothing\neq J\subseteq I,
\end{equation}
respectively.
Then the following assertions hold.
\begin{enumerate}
\item[(i)]
The mapping $r$ is a well-defined surjective
holomorphic mapping.

\item[(ii)]
The mapping $j$ is a holomorphic embedding.
\item[(iii)]
The identity
\(
r\circ j=\operatorname{id}_{G_3}
\)
holds.

\item[(iv)]
The mapping $\mathcal R=j\circ r$ is a
holomorphic retraction of $\G$ onto $j(G_3)$.

\item[(v)]
For every $\textbf{s},\textbf{w}\in G_3$,
\[
c_{\G}\big(j(\textbf{s}),j(\textbf{w})\big)
=
c_{G_3}(\textbf{s},\textbf{w}),
~~
k_{\G}\big(j(\textbf{s}),j(\textbf{w})\big)
=
k_{G_3}(\textbf{s},\textbf{w}),
~\text{
and}~~~
\ell_{\G}\big(j(\textbf{s}),j(\textbf{w})\big)
=
\ell_{G_3}(\textbf{s},\textbf{w}).
\]
\end{enumerate}
In particular, the symmetrized tridisc is
biholomorphic to a holomorphic retract of $\G$.
Moreover, the global equality
\(
c_{\G}=\ell_{\G}
\)
fails.
\end{thm}
\begin{proof}
Let $\textbf{x}\in\G$. By the defining
stability condition,
\(
R_{\textbf{x}}(\textbf{z})\neq0,
\textbf{z}\in\overline{\D}^{\,3}.
\)
Restricting $R_{\textbf{x}}$ to the diagonal,
we obtain
\begin{align*}
R_{\textbf{x}}(z,z,z)
=
1-(x_1+x_2+x_3)z+
(x_{12}+x_{13}+x_{23})z^2-tz^3.
\end{align*}
Since $(z,z,z)\in\overline{\D}^{\,3}$
whenever $z\in\overline{\D}$, the polynomial
$R_{\textbf{x}}(z,z,z)$ has no zeros in
$\overline{\D}$.
By the fundamental theorem of algebra,
there exist $a_1,a_2,a_3\in\mathbb C$,
allowing some of them to be zero, such that
\[
R_{\textbf{x}}(z,z,z)
=
\prod_{i=1}^{3}(1-a_i z).
\]
The nonvanishing of this polynomial on
$\overline{\D}$ implies
\[
|a_i|<1,\qquad i=1,2,3.
\]
Indeed, if $|a_i|\geq1$, then $a_i\neq0$
and $z=a_i^{-1}\in\overline{\D}$ would
be a zero.
Comparing coefficients, we obtain
\[
x_1+x_2+x_3=a_1+a_2+a_3,~
x_{12}+x_{13}+x_{23}
=
a_1a_2+a_1a_3+a_2a_3,~\text{
and}~
t=a_1a_2a_3.
\]

Therefore
\(
r(\textbf{x})
=
\left(
a_1+a_2+a_3,\,
a_1a_2+a_1a_3+a_2a_3,\,
a_1a_2a_3
\right)
\in G_3.
\)
Thus $r$ is well defined. Its holomorphicity
follows immediately from its coordinate
representation.
Let $\textbf{s}=(s_1,s_2,s_3)\in G_3$.
By the definition of $G_3$, the polynomial
\[
q_{\textbf{s}}(z)
=
1-s_1z+s_2z^2-s_3z^3
\]
has no zeros in $\overline{\D}$.
The defining polynomial associated with
$j(\textbf{s})$ is
\begin{align*}
R_{j(\textbf{s})}(\textbf{z})
=
1-\frac{s_1}{3}(z_1+z_2+z_3)+
\frac{s_2}{3}
(z_1z_2+z_1z_3+z_2z_3)-s_3z_1z_2z_3.
\end{align*}
Observe that $R_{j(\textbf{s})}$ is symmetric
in $z_1,z_2,z_3$ and is affine in each
variable separately.
Furthermore,
\(
R_{j(\textbf{s})}(z,z,z)
=
q_{\textbf{s}}(z).
\)
Thus $R_{j(\textbf{s})}$ is precisely the
symmetric multiaffine polarization of
$q_{\textbf{s}}$.
Suppose, towards a contradiction, that
there exists
\(
\textbf{z}=(z_1,z_2,z_3)
\in\overline{\D}^{\,3}
\)
such that
\(
R_{j(\textbf{s})}(\textbf{z})=0.
\)
Since $\overline{\D}$ is a convex circular
region, the Grace--Walsh--Szeg\H{o}
coincidence theorem \cite{RS} gives a
point $\zeta\in\overline{\D}$ such that
\[
R_{j(\textbf{s})}(z_1,z_2,z_3)
=
R_{j(\textbf{s})}(\zeta,\zeta,\zeta).
\]
Consequently,
\(
0
=
R_{j(\textbf{s})}(\zeta,\zeta,\zeta)
=
q_{\textbf{s}}(\zeta).
\)
This contradicts the stability of
$q_{\textbf{s}}$ on $\overline{\D}$.
Therefore
\(
R_{j(\textbf{s})}(\textbf{z})\neq0
\)
for every $\textbf{z}\in\overline{\D}^{\,3}$,
and hence
\(
j(\textbf{s})\in\G.
\)
The mapping $j$ is holomorphic because
each of its coordinate functions is linear
in $\textbf{s}$.
For $\textbf{s}\in G_3$, we have
\[
\sum_{|J|=1}j(\textbf{s})_J
=
3\frac{s_1}{3}=s_1,
\quad \text{
and}\quad
\sum_{|J|=2}j(\textbf{s})_J
=
3\frac{s_2}{3}=s_2.
\]
Moreover,
\(
j(\textbf{s})_I=s_3.
\)
It follows that
\(
r(j(\textbf{s}))
=
(s_1,s_2,s_3)
=
\textbf{s}.
\)
Therefore
\(
r\circ j=\operatorname{id}_{G_3}.
\)
In particular, $r$ is surjective and $j$
is injective.
Since the inverse of $j$ on its image is
the restriction of the holomorphic mapping
$r$, the mapping $j$ is a holomorphic
embedding.

Define
\(
\mathcal R=j\circ r:\G\longrightarrow\G.
\)
Using the identity $r\circ j=\operatorname{id}_{G_3}$,
we obtain
\begin{align*}
\mathcal R^2
&=
j\circ r\circ j\circ r\\
&=
j\circ\operatorname{id}_{G_3}\circ r\\
&=
j\circ r\\
&=
\mathcal R.
\end{align*}
Moreover,
\(
\mathcal R(\G)=j(G_3).
\)
Thus $\mathcal R$ is a holomorphic retraction
of $\G$ onto $j(G_3)$.
By Lemma \ref{lem:retract-invariants},
the mappings $j$ and $r$ give
\[
\delta_{\G}\big(j(\textbf{s}),j(\textbf{w})\big)
=
\delta_{G_3}(\textbf{s},\textbf{w}),
\]
where $\delta$ denotes any one of $c$, $k$
and $\ell$.
This proves assertion (v).

It is known that the Lempert function on
the symmetrized tridisc does not satisfy
the triangle inequality \cite{NPZ}.
Since the Carath\'eodory distance satisfies
the triangle inequality, there exist
$\textbf{s},\textbf{w}\in G_3$ such that
\[
c_{G_3}(\textbf{s},\textbf{w})
<
\ell_{G_3}(\textbf{s},\textbf{w}).
\]
By assertion (v),
\begin{align*}
c_{\G}\big(j(\textbf{s}),j(\textbf{w})\big)
&=
c_{G_3}(\textbf{s},\textbf{w})\\
&<
\ell_{G_3}(\textbf{s},\textbf{w})\\
&=
\ell_{\G}\big(j(\textbf{s}),j(\textbf{w})\big).
\end{align*}
Consequently, the global equality
$c_{\G}=\ell_{\G}$ fails.
This completes the proof.
\end{proof}

\subsection{Consequences of the holomorphic retraction}

The preceding theorem establishes more than
the failure of the equality between the
Carath\'eodory distance and the Lempert
function.
Since all three intrinsic quantities are
preserved on the embedded symmetrized tridisc,
the failure of the triangle inequality for
the Lempert function can also be transferred
to the ambient domain.

\begin{cor}\label{cor:Lempert-not-distance}
The Lempert function $\ell_{\G}$ does not
satisfy the triangle inequality.
In particular, there exist points
$\textbf{x},\textbf{y}\in\G$ such that
\[
c_{\G}(\textbf{x},\textbf{y})
\leq
k_{\G}(\textbf{x},\textbf{y})
<
\ell_{\G}(\textbf{x},\textbf{y}).
\]
\end{cor}

\begin{proof}
By \cite{NPZ}, there exist
$\textbf{s},\textbf{w},\textbf{v}\in G_3$
such that
\begin{align*}
\ell_{G_3}(\textbf{s},\textbf{v})
>
\ell_{G_3}(\textbf{s},\textbf{w})\\
+
\ell_{G_3}(\textbf{w},\textbf{v}).
\end{align*}
Put
\(
\textbf{x}=j(\textbf{s}),
\textbf{y}=j(\textbf{w}),
\textbf{u}=j(\textbf{v}).
\)
By Theorem \ref{thm:retract},
\begin{align*}
\ell_{\G}(\textbf{x},\textbf{u})
&=
\ell_{G_3}(\textbf{s},\textbf{v})\\
&>
\ell_{G_3}(\textbf{s},\textbf{w})
+
\ell_{G_3}(\textbf{w},\textbf{v})\\
&=
\ell_{\G}(\textbf{x},\textbf{y})
+
\ell_{\G}(\textbf{y},\textbf{u}).
\end{align*}
Hence $\ell_{\G}$ fails to satisfy the
triangle inequality.
Since $k_{\G}$ is a distance and
$k_{\G}\leq\ell_{\G}$, we have
\begin{align*}
k_{\G}(\textbf{x},\textbf{u})
&\leq
k_{\G}(\textbf{x},\textbf{y})
+
k_{\G}(\textbf{y},\textbf{u})\\
&\leq
\ell_{\G}(\textbf{x},\textbf{y})
+
\ell_{\G}(\textbf{y},\textbf{u})\\
&<
\ell_{\G}(\textbf{x},\textbf{u}).
\end{align*}
Combining this with
$c_{\G}\leq k_{\G}$ proves the assertion.
\end{proof}
The failure of the Lempert equality also
provides an obstruction to the existence of
a biholomorphic realization of $\G$ as a
bounded convex domain.

\begin{cor}\label{cor:nonconvex-realization}
The domain $\G$ is not biholomorphic to
any bounded convex domain.
\end{cor}

\begin{proof}
Suppose that there exists a bounded convex
domain $U$ and a biholomorphic mapping
\[
F:\G\longrightarrow U.
\]
By Lempert's theorem,
\(
c_U=k_U=\ell_U.
\)
Since the Carath\'eodory distance and the
Lempert function are biholomorphically
invariant, we obtain
\begin{align*}
c_{\G}(\textbf{x},\textbf{y})
&=
c_U(F(\textbf{x}),F(\textbf{y}))\\
&=
\ell_U(F(\textbf{x}),F(\textbf{y}))\\
&=
\ell_{\G}(\textbf{x},\textbf{y})
\end{align*}
for all $\textbf{x},\textbf{y}\in\G$.
This contradicts Theorem \ref{thm:retract}.
\end{proof}

\subsection{Complex geodesics arising from coordinate functions}
Although the global Lempert equality fails,
this does not exclude the existence of
individual analytic discs on which all three
intrinsic quantities coincide.
An effective method for constructing such
discs is to identify analytic mappings
from $\D$ into $\G$ that admit holomorphic
left inverses.
The coordinate functions of $\G$ provide
a natural family of such left inverses.
The following proposition identifies the
corresponding complex geodesics explicitly.

\begin{prop}\label{prop:axis-geodesic}
For every nonempty subset $J$ of $I$, define
\(
\iota_J:\D\longrightarrow\mathbb C^7
\)
by
\[
\big(\iota_J(\lambda)\big)_K
=
\begin{cases}
\lambda,&K=J,\\
0,&K\neq J.
\end{cases}
\]
Then $\iota_J(\D)\subseteq\G$.
Moreover, the coordinate projection
\[
\pi_J:\G\longrightarrow\D,
\qquad
\pi_J(\textbf{x})=x_J,
\]
is a holomorphic left inverse of $\iota_J$.
In particular, for every $\lambda,\mu\in\D$,
\begin{align*}
c_{\G}\big(\iota_J(\lambda),\iota_J(\mu)\big)
&=
k_{\G}\big(\iota_J(\lambda),\iota_J(\mu)\big)\\
&=
\ell_{\G}\big(\iota_J(\lambda),\iota_J(\mu)\big)\\
&=
\rho(\lambda,\mu).
\end{align*}
In particular, every coordinate disc
$\iota_J$ is a complex geodesic of $\G$.
\end{prop}

\begin{proof}
Fix a nonempty subset $J$ of $I$ and
let $\lambda\in\D$.
The defining polynomial associated with
$\iota_J(\lambda)$ is
\[
R_{\iota_J(\lambda)}(\textbf{z})
=
1+(-1)^{|J|}\lambda z_J.
\]
For $\textbf{z}\in\overline{\D}^{\,3}$,
we have
\(
|\lambda z_J|
\leq|\lambda|<1.
\)
Therefore
\[
|R_{\iota_J(\lambda)}(\textbf{z})|
\geq1-|\lambda z_J|
>0.
\]
Thus
\(
\iota_J(\lambda)\in\G.
\)
By Proposition \ref{radial},
\(
|x_J|<1, \textbf{x}\in\G.
\)
Hence $\pi_J$ is a well-defined holomorphic
mapping from $\G$ into $\D$.
By construction,
\[
(\pi_J\circ\iota_J)(\lambda)=\lambda.
\]
Therefore
\(
\pi_J\circ\iota_J=\operatorname{id}_{\D}.
\)
Applying Lemma \ref{lem:retract-invariants}
with $W=\D$ and $U=\G$, we obtain
\[
\delta_{\G}\big(\iota_J(\lambda),\iota_J(\mu)\big)
=
\delta_{\D}(\lambda,\mu)
\]
for $\delta=c,k,\ell$.
Finally, on the unit disc,
\(
c_{\D}=k_{\D}=\ell_{\D}=\rho.
\)
This proves the assertion.
\end{proof}
The coordinate projections also provide
explicit lower estimates for the intrinsic
distances between arbitrary points of $\G$.
These estimates are useful even when the
exact values of the intrinsic distances
are not available.

\begin{cor}\label{cor:coordinate-distance-estimates}
For every $\textbf{x},\textbf{y}\in\G$,
\[
\max_{\varnothing\neq J\subseteq I}
\rho(x_J,y_J)
\leq
c_{\G}(\textbf{x},\textbf{y})
\leq
k_{\G}(\textbf{x},\textbf{y})
\leq
\ell_{\G}(\textbf{x},\textbf{y}).
\]
In particular,
\[
c_{\G}(\textbf{0},\textbf{x})
\geq
\tanh^{-1}
\left(
\max_{\varnothing\neq J\subseteq I}|x_J|
\right).
\]
\end{cor}

\begin{proof}
For every nonempty subset $J$ of $I$,
the coordinate projection $\pi_J$ maps
$\G$ holomorphically into $\D$.
Therefore
\begin{align*}
\rho(x_J,y_J)
&=
c_{\D}\big(\pi_J(\textbf{x}),
           \pi_J(\textbf{y})\big)\\
&\leq
c_{\G}(\textbf{x},\textbf{y}).
\end{align*}
Taking the maximum over all nonempty
subsets $J$ proves the first inequality.
The remaining inequalities follow from
\eqref{eq:intrinsic-inequalities}.
Taking $\textbf{y}=\textbf{0}$ and using
\[
\rho(0,x_J)=\tanh^{-1}|x_J|
\]
gives the final assertion.
\end{proof}

\subsection{Complex geodesics attached to the distinguished boundary}
In addition to the coordinate geodesics,
the analytic discs constructed in
Theorem \ref{disc} provide a considerably
larger family of complex geodesics.
Indeed, the highest-order coordinate of
each such analytic disc is an automorphism
of the unit disc. This observation shows
that every point of $\G$ lies on a complex
geodesic whose boundary is contained in
the distinguished boundary of $\G$.

\begin{thm}\label{thm:boundary-attached-geodesics}
Let $\textbf{x}\in\G$, and let
\(
f_{\textbf{x}}:\overline{\D}\longrightarrow\Gamma_E
\)
be the analytic disc constructed in
Theorem \ref{disc}.
Then $f_{\textbf{x}}|_{\D}$ is a complex
geodesic of $\G$.
More precisely, for every $\lambda,\mu\in\D$,
\begin{align*}
c_{\G}\big(f_{\textbf{x}}(\lambda),
           f_{\textbf{x}}(\mu)\big)
&=
k_{\G}\big(f_{\textbf{x}}(\lambda),
           f_{\textbf{x}}(\mu)\big)\\
&=
\ell_{\G}\big(f_{\textbf{x}}(\lambda),
              f_{\textbf{x}}(\mu)\big)\\
&=
\rho(\lambda,\mu).
\end{align*}
Furthermore,
\(
f_{\textbf{x}}(0)=\textbf{x},
f_{\textbf{x}}(\T)\subseteq K.
\)
Moreover, every point of $\G$ lies on
a complex geodesic attached to its
distinguished boundary.
\end{thm}

\begin{proof}
Write $t=t(\textbf{x})$.
By Theorem \ref{disc}, the highest-order
coordinate of $f_{\textbf{x}}(\lambda)$
is given by
\[
t(f_{\textbf{x}}(\lambda))
=
\frac{t+\lambda}{1+\overline{t}\lambda}.
\]
Since $|t|<1$, the function
\[
\phi_t(\lambda)
=
\frac{t+\lambda}{1+\overline{t}\lambda}
\]
is an automorphism of $\D$.
Its inverse is
\[
\phi_t^{-1}(w)
=
\frac{w-t}{1-\overline{t}w}.
\]
Define
\(
F_{\textbf{x}}:\G\longrightarrow\D
\)
by
\[
F_{\textbf{x}}(\textbf{y})
=
\frac{t(\textbf{y})-t(\textbf{x})}
{1-\overline{t(\textbf{x})}t(\textbf{y})}.
\]
Since the highest-order coordinate maps
$\G$ into $\D$, the function
$F_{\textbf{x}}$ is holomorphic.
Moreover,
\begin{align*}
F_{\textbf{x}}(f_{\textbf{x}}(\lambda))
&=
\phi_t^{-1}
\big(t(f_{\textbf{x}}(\lambda))\big)\\
&=
\phi_t^{-1}(\phi_t(\lambda))\\
&=
\lambda.
\end{align*}
Thus
\(
F_{\textbf{x}}\circ f_{\textbf{x}}
=
\operatorname{id}_{\D}.
\)
The asserted identities now follow from
Lemma \ref{lem:retract-invariants}.
The remaining assertions follow directly
from Theorem \ref{disc}.
\end{proof}

\begin{rem}
The preceding theorem reveals an interesting
feature of the intrinsic geometry of $\G$.
Although the global equality between the
Carath\'eodory distance and the Lempert
function fails, every point of $\G$ belongs
to a complex geodesic that extends
continuously to the closed unit disc and
whose boundary is contained in $K$.
Thus the existence of distinguished-boundary
attached complex geodesics through every
point does not imply the global validity
of the Lempert theorem.
The obstruction concerns the existence of
suitable geodesics joining arbitrary pairs
of points, rather than the existence of
individual complex geodesics.
\end{rem}
\section{A Hardy space on the distinguished boundary}
\label{sec:Hardy-space}
Having obtained an explicit description of
the distinguished boundary $K$ of $\G$,
we now turn to the construction of a Hardy
space associated with this boundary.
In the classical theory of Hardy spaces on
the unit disc and the polydisc, normalized
Haar measure on the distinguished boundary
provides a natural Hilbert-space structure.
For the present domain, however, the
distinguished boundary is not itself a
compact group equipped with a canonical
Haar measure. Although $K$ admits a natural
action of the torus $\T^3$, this action does
not determine a unique invariant probability
measure.
Furthermore, an arbitrary probability
measure with full support on $K$ need not
give rise to bounded point evaluations in
the interior of $\G$.
It is therefore necessary to construct a
boundary measure that is compatible with
both the analytic structure of $\G$ and
its torus symmetry.
The analytic discs obtained in
Theorem \ref{disc} provide an effective
method for constructing such a measure.
The essential idea is to transport interior
volume to the distinguished boundary by
means of these discs and subsequently
average the resulting measure under the
natural torus action.
The resulting Hardy space will provide
the framework for the study of the
Szeg\H{o} kernel, coordinate multiplication
operators and Toeplitz operators in the
subsequent sections.

\subsection{Construction of an invariant boundary measure}
Let $dV$ denote Lebesgue volume measure on
$\mathbb C^7$. Since $\G$ is a bounded
nonempty domain, its volume satisfies
\(
0<\operatorname{Vol}(\G)<\infty.
\)
Define the normalized volume measure
\[
d\nu(\textbf{x})
=
\frac{dV(\textbf{x})}
{\operatorname{Vol}(\G)}.
\]
Let $m$ denote normalized Haar measure
on $\T$, and let $m_3$ denote normalized
Haar measure on $\T^3$.
For every $\textbf{x}\in\G$, let
$f_{\textbf{x}}$ be the analytic disc
constructed in Theorem \ref{disc}.
Recall that
\(
f_{\textbf{x}}(0)=\textbf{x},
f_{\textbf{x}}(\D)\subseteq\G,
\)
and
\(
f_{\textbf{x}}(\T)\subseteq K.
\)
The explicit formula for $f_{\textbf{x}}$
shows that the mapping
\[
F:\G\times\T\longrightarrow K,
\quad
F(\textbf{x},\lambda)
=
f_{\textbf{x}}(\lambda),
\]
is continuous and, in particular, Borel
measurable.
This mapping allows us to transfer the
product probability measure $\nu\times m$
to the distinguished boundary.

\begin{defn}\label{def:Hardy-boundary-measure}
Let $\mu_0$ be the pushforward measure
\(
\mu_0=F_*(\nu\times m).
\)
Equivalently, for every bounded Borel
measurable function $g$ on $K$,
\begin{equation}\label{eq:mu0-definition}
\int_{K}g\,d\mu_0
=
\int_{\G}\int_{\T}
g(f_{\textbf{x}}(\lambda))
\,dm(\lambda)\,d\nu(\textbf{x}).
\end{equation}
Define the torus average $\mu_1$ of $\mu_0$
by
\begin{equation}\label{eq:mu1-definition}
\int_{K}g\,d\mu_1
=
\int_{\T^3}\int_{K}
g(L_{\boldsymbol\omega}\textbf{x})
\,d\mu_0(\textbf{x})
\,dm_3(\boldsymbol\omega).
\end{equation}
Since $K$ is a compact metric space,
choose a countable dense subset
\(
\{\textbf{a}_n:n\geq1\}\subseteq K.
\)
Let
\[
\sigma
=
\sum_{n=1}^{\infty}2^{-n}
\delta_{\textbf{a}_n},
\]
where $\delta_{\textbf{a}_n}$ denotes the
Dirac measure at $\textbf{a}_n$.
Define the torus average $\mu_2$ of
$\sigma$ by
\begin{equation}\label{eq:mu2-definition}
\int_{K}g\,d\mu_2
=
\sum_{n=1}^{\infty}2^{-n}
\int_{\T^3}
g(L_{\boldsymbol\omega}\textbf{a}_n)
\,dm_3(\boldsymbol\omega).
\end{equation}
Finally, put
\begin{equation}\label{eq:Hardy-measure}
\mu=\frac12(\mu_1+\mu_2).
\end{equation}
The Hardy space associated with $\mu$ is
defined by
\begin{equation}\label{eq:Hardy-space-definition}
H^2_\mu
=
\overline{\mathbb C[x]}^{\,L^2(K,\mu)},
\end{equation}
where $\mathbb C[x]$ denotes the algebra
of polynomials in the seven coordinate
functions.
\end{defn}

\begin{rem}
The two components of the measure $\mu$
serve different purposes.
The measure $\mu_1$ is constructed using boundary-attached
analytic discs and plays a crucial role in establishing
estimates for the values of holomorphic functions at
interior points in terms of their boundary $L^2$-norms.
The measure $\mu_2$ ensures that every
nonempty relatively open subset of $K$
has positive measure.
The averaging procedure makes both measures
invariant under the action of $\T^3$.
The resulting measure is not canonical.
In particular, different choices of the
dense sequence may produce different
boundary measures and different Hardy
norms.
\end{rem}

\subsection{Invariance, support and volume domination}
We first establish the fundamental properties
of the measure $\mu$.
The most important of these properties is
a quantitative domination of normalized
interior volume by the boundary measure.
This estimate will subsequently imply
boundedness of point evaluations and the
existence of a continuous mapping from
the polynomial closure into the space
of holomorphic functions on $\G$.

\begin{prop}\label{prop:Hardy-measure-properties}
The measure $\mu$ defined in
\eqref{eq:Hardy-measure} is a probability
measure on $K$ satisfying the following
properties.

\begin{enumerate}
\item[(i)]
The measure $\mu$ is invariant under the
natural action of $\T^3$.

\item[(ii)]
The measure $\mu$ has full support:
\(
\operatorname{supp}\mu=K.
\)

\item[(iii)]
For every polynomial $p\in\mathbb C[x]$,
\begin{equation}\label{eq:volume-domination}
\int_{\G}|p(\textbf{x})|^2\,d\nu(\textbf{x})
\leq
2\int_{K}|p(\textbf{x})|^2\,d\mu(\textbf{x}).
\end{equation}

\item[(iv)]
For every compact subset $C$ of $\G$,
there exists a constant $M_C>0$ such that
\begin{equation}\label{eq:local-Hardy-estimate}
\sup_{\textbf{x}\in C}|p(\textbf{x})|
\leq
M_C\|p\|_{L^2(\mu)}
\end{equation}
for every polynomial $p$.
\end{enumerate}
\end{prop}

\begin{proof} Since $\nu$ and $m$ are probability measures,
their product is a probability measure.
Therefore
\(
\mu_0(K)=1.
\)
Similarly, averaging a probability measure
with respect to normalized Haar measure
preserves its total mass. Hence
\(
\mu_1(K)=1.
\)
Moreover,
\[
\sigma(K)
=
\sum_{n=1}^{\infty}2^{-n}=1,
\]
and consequently
\(
\mu_2(K)=1.
\)
It follows that
\[
\mu(K)=\frac12(1+1)=1.
\]
Fix $\boldsymbol\eta\in\T^3$.
For every continuous function $g$ on $K$,
\begin{align*}
&\int_{K}
g(L_{\boldsymbol\eta}\textbf{x})
\,d\mu_1(\textbf{x})\\
&=
\int_{\T^3}\int_{K}
g(L_{\boldsymbol\eta}
L_{\boldsymbol\omega}\textbf{x})
\,d\mu_0(\textbf{x})
\,dm_3(\boldsymbol\omega)\\
&=
\int_{\T^3}\int_{K}
g(L_{\boldsymbol\eta\boldsymbol\omega}
\textbf{x})
\,d\mu_0(\textbf{x})
\,dm_3(\boldsymbol\omega).
\end{align*}
By translation invariance of Haar measure,
the last expression is equal to
\[
\int_{\T^3}\int_{K}
g(L_{\boldsymbol\omega}\textbf{x})
\,d\mu_0(\textbf{x})
\,dm_3(\boldsymbol\omega)
=
\int_{K}g\,d\mu_1.
\]
Thus $\mu_1$ is invariant under the torus
action.
The same argument applied to $\sigma$
shows that $\mu_2$ is invariant.
Consequently, their average $\mu$ is
also invariant.
Let $O$ be a nonempty relatively open
subset of $K$.
Since the sequence $(\textbf{a}_n)$ is
dense in $K$, there exists $n_0$ such
that
\(
\textbf{a}_{n_0}\in O.
\)
Consider the continuous mapping
\[
\T^3\longrightarrow K,
\quad
\boldsymbol\omega
\longmapsto
L_{\boldsymbol\omega}\textbf{a}_{n_0}.
\]
At the identity element
$\boldsymbol{1}=(1,1,1)$, its value is
$\textbf{a}_{n_0}\in O$.
By continuity, there exists an open
neighbourhood $W$ of $\boldsymbol{1}$
in $\T^3$ such that
\(
L_{\boldsymbol\omega}\textbf{a}_{n_0}
\in O,
\quad \boldsymbol\omega\in W.
\)
Every nonempty open subset of $\T^3$
has positive Haar measure. Hence
\(
m_3(W)>0.
\)
Using the definition of $\mu_2$, we obtain
\begin{align*}
\mu_2(O)
&=
\sum_{n=1}^{\infty}2^{-n}
\int_{\T^3}
\mathbf1_O(L_{\boldsymbol\omega}
\textbf{a}_n)
\,dm_3(\boldsymbol\omega)\\
&\geq
2^{-n_0}m_3(W)>0.
\end{align*}
Consequently,
\(
\mu(O)
\geq\frac12\mu_2(O)>0.
\)
Since $O$ was arbitrary, we conclude that
\(
\operatorname{supp}\mu=K.
\)

Let $p\in\mathbb C[x]$ and fix
$\textbf{x}\in\G$.
The function
\(
\lambda\longmapsto p(f_{\textbf{x}}(\lambda))
\)
is holomorphic on $\D$ and continuous on
$\overline{\D}$.
Therefore
\(
\lambda\longmapsto
|p(f_{\textbf{x}}(\lambda))|^2
\)
is subharmonic on $\D$.
By the submean-value inequality,
\begin{align*}
|p(\textbf{x})|^2
&=
|p(f_{\textbf{x}}(0))|^2\\
&\leq
\int_{\T}
|p(f_{\textbf{x}}(\lambda))|^2
\,dm(\lambda).
\end{align*}
Integrating over $\G$ with respect to
$\nu$, we obtain
\begin{align*}
\int_{\G}|p(\textbf{x})|^2\,d\nu(\textbf{x})
&\leq
\int_{\G}\int_{\T}
|p(f_{\textbf{x}}(\lambda))|^2
\,dm(\lambda)\,d\nu(\textbf{x})\\
&=
\int_{K}|p(\textbf{x})|^2\,d\mu_0(\textbf{x}).
\end{align*}
Thus
\begin{equation}\label{eq:mu0-domination}
\int_{\G}|p|^2\,d\nu
\leq
\int_{K}|p|^2\,d\mu_0.
\end{equation}
For every $\boldsymbol\omega\in\T^3$,
the mapping $L_{\boldsymbol\omega}$ is
a linear automorphism of $\G$.
Moreover, each coordinate is multiplied
by a unimodular scalar. Therefore
$L_{\boldsymbol\omega}$ preserves Lebesgue
volume and hence the normalized measure
$\nu$.
Consequently,
\[
\int_{\G}
|p(L_{\boldsymbol\omega}\textbf{x})|^2
\,d\nu(\textbf{x})
=
\int_{\G}|p(\textbf{x})|^2\,d\nu(\textbf{x}).
\]

Applying \eqref{eq:mu0-domination} to the
polynomial $p\circ L_{\boldsymbol\omega}$,
we obtain
\[
\int_{\G}|p|^2\,d\nu
\leq
\int_{K}
|p(L_{\boldsymbol\omega}\textbf{x})|^2
\,d\mu_0(\textbf{x}).
\]
Integrating over $\T^3$ yields
\begin{align*}
\int_{\G}|p|^2\,d\nu
&\leq
\int_{\T^3}\int_{K}
|p(L_{\boldsymbol\omega}\textbf{x})|^2
\,d\mu_0(\textbf{x})
\,dm_3(\boldsymbol\omega)\\
&=
\int_{K}|p|^2\,d\mu_1.
\end{align*}
Since
\(
\mu=\frac12(\mu_1+\mu_2),
\)
we have
\[
\int_{K}|p|^2\,d\mu_1
\leq
2\int_{K}|p|^2\,d\mu.
\]
Combining these inequalities proves
\eqref{eq:volume-domination}.

Let $C$ be a compact subset of $\G$.
Choose $r>0$ sufficiently small that
\(
B(\textbf{x},r)\subseteq\G,
 \textbf{x}\in C.
\)
Since $|p|^2$ is subharmonic on
$\mathbb C^7$, the mean-value inequality
gives
\[
|p(\textbf{x})|^2
\leq
\frac{1}{\operatorname{Vol}(B(\textbf{0},r))}
\int_{B(\textbf{x},r)}|p|^2\,dV.
\]
Hence
\begin{align*}
|p(\textbf{x})|^2
&\leq
\frac{\operatorname{Vol}(\G)}
{\operatorname{Vol}(B(\textbf{0},r))}
\int_{\G}|p|^2\,d\nu\\
&\leq
\frac{2\operatorname{Vol}(\G)}
{\operatorname{Vol}(B(\textbf{0},r))}
\int_{K}|p|^2\,d\mu.
\end{align*}
Thus, with
\(
M_C
=
\left(
\frac{2\operatorname{Vol}(\G)}
{\operatorname{Vol}(B(\textbf{0},r))}
\right)^{1/2},
\)
we obtain
\[
\sup_{\textbf{x}\in C}|p(\textbf{x})|
\leq
M_C\|p\|_{L^2(\mu)}.
\]
This completes the proof.
\end{proof}

\subsection{Holomorphic realization of the Hardy space}
The Hardy space $H^2_\mu$ has so far been
defined as a closed subspace of the boundary
space $L^2(K,\mu)$.
Its elements are therefore equivalence
classes of boundary functions rather than
holomorphic functions on $\G$.
The local estimates established above
allow us to associate a holomorphic
function with each element of $H^2_\mu$.
However, the existence of such a
correspondence does not automatically
imply its injectivity. It is necessary
to show that a nonzero boundary vector
cannot have identically zero holomorphic
realization.
The torus symmetry of the measure and
the finite-dimensionality of the associated
weight spaces will be essential in proving
this assertion.

\begin{thm}\label{thm:Hardy-realization}
There exists a unique continuous linear
mapping
\(
\mathcal J:H^2_\mu\longrightarrow\mathcal O(\G)
\)
that agrees with the usual holomorphic
interpretation of polynomials.
Moreover, the following assertions hold.

\begin{enumerate}
\item[(i)]
The mapping $\mathcal J$ is injective.

\item[(ii)]
If $(p_n)$ is a sequence of polynomials
converging to $h$ in $H^2_\mu$, then
$p_n$ converges locally uniformly on
$\G$ to $\mathcal Jh$.

\item[(iii)]
For every compact subset $C$ of $\G$,
there exists $M_C>0$ such that
\[
\sup_{\textbf{x}\in C}
|(\mathcal Jh)(\textbf{x})|
\leq
M_C\|h\|_{H^2_\mu}.
\]

\item[(iv)]
The mapping $\mathcal J$ takes $H^2_\mu$
continuously into the normalized Bergman
space
\[
A^2_\nu(\G)
=
\mathcal O(\G)\cap L^2(\G,\nu),
\quad\text{
and}\quad
\|\mathcal Jh\|_{A^2_\nu(\G)}
\leq
\sqrt{2}\|h\|_{H^2_\mu}.
\]
\end{enumerate}
Consequently, $H^2_\mu$ admits a faithful
realization as a reproducing kernel Hilbert
space of holomorphic functions on $\G$.
\end{thm}

\begin{proof}
Let $h\in H^2_\mu$.
By the definition of $H^2_\mu$, there
exists a sequence of polynomials $(p_n)$
such that
\[
\|p_n-h\|_{L^2(\mu)}\longrightarrow0.
\]
In particular, $(p_n)$ is a Cauchy
sequence in $L^2(\mu)$.
Let $C$ be a compact subset of $\G$.
By Proposition \ref{prop:Hardy-measure-properties},
\[
\sup_{\textbf{x}\in C}
|p_n(\textbf{x})-p_k(\textbf{x})|
\leq
M_C\|p_n-p_k\|_{L^2(\mu)}.
\]
Therefore $(p_n)$ is uniformly Cauchy
on every compact subset of $\G$.
It follows that there exists a holomorphic
function $f\in\mathcal O(\G)$ such that
\(
p_n\longrightarrow f
\)
locally uniformly on $\G$.
Define
\(
\mathcal Jh=f.
\)
If $(q_n)$ is another sequence of
polynomials converging to $h$ in
$L^2(\mu)$, then
\[
\|p_n-q_n\|_{L^2(\mu)}\longrightarrow0.
\]
The same local estimate implies that
$p_n-q_n$ converges locally uniformly
to zero.
Thus the definition of $\mathcal Jh$
is independent of the approximating
sequence.
Linearity follows immediately from the
construction. For every compact subset $C$ of $\G$,
we have
\[
\sup_{\textbf{x}\in C}|p_n(\textbf{x})|
\leq
M_C\|p_n\|_{L^2(\mu)}.
\]
Passing to the limit gives
\[
\sup_{\textbf{x}\in C}
|(\mathcal Jh)(\textbf{x})|
\leq
M_C\|h\|_{H^2_\mu}.
\]
Consequently, $\mathcal J$ is continuous
with respect to the compact-open topology
on $\mathcal O(\G)$.
Uniqueness follows from the density of
polynomials in $H^2_\mu$.
For $\boldsymbol\omega\in\T^3$, define
\[
\mathcal U_{\boldsymbol\omega}h
=
h\circ L_{\boldsymbol\omega}.
\]
The invariance of $\mu$ implies
\(
\|\mathcal U_{\boldsymbol\omega}h\|_{L^2(\mu)}
=
\|h\|_{L^2(\mu)}.
\)
Moreover,
\(
\mathcal U_{\boldsymbol\omega}^{-1}
=
\mathcal U_{\overline{\boldsymbol\omega}}.
\)
Thus $\mathcal U_{\boldsymbol\omega}$
is unitary on $L^2(K,\mu)$. Since the torus action preserves the
polynomial algebra, $H^2_\mu$ is
invariant under $\mathcal U_{\boldsymbol\omega}$
and its inverse.
Consequently,
\[
\boldsymbol\omega
\longmapsto
\mathcal U_{\boldsymbol\omega}|_{H^2_\mu}
\]
is a unitary representation of $\T^3$.
This representation is strongly continuous.
Indeed, strong continuity is immediate
on polynomials, and it extends to
$H^2_\mu$ by polynomial density and
unitarity.
For each $m\in\mathbb Z^3$, define the
Fourier projection
\[
\mathcal P_mh
=
\int_{\T^3}
\overline{\boldsymbol\omega^m}
\mathcal U_{\boldsymbol\omega}h
\,dm_3(\boldsymbol\omega),
\]
where the integral is understood in
the Hilbert-space norm.
For a multi-index
$\alpha=(\alpha_J)\in\mathbb N^7$, put
\[
x^\alpha
=
\prod_{\varnothing\neq J\subseteq I}
x_J^{\alpha_J}
\quad \text{
and}\quad
d(\alpha)
=
\sum_{\varnothing\neq J\subseteq I}
\alpha_J\mathbf1_J.
\]
Here $\mathbb N$ denotes the set of
nonnegative integers.
The torus action gives
\[
\mathcal U_{\boldsymbol\omega}x^\alpha
=
\boldsymbol\omega^{d(\alpha)}x^\alpha.
\]
Therefore
\begin{align*}
\mathcal P_mx^\alpha
&=
\int_{\T^3}
\boldsymbol\omega^{d(\alpha)-m}
x^\alpha\,dm_3(\boldsymbol\omega)\\
&=
\begin{cases}
x^\alpha,&d(\alpha)=m,\\
0,&d(\alpha)\neq m.
\end{cases}
\end{align*}
For $m\in\mathbb N^3$, the set
\[
\mathcal I_m
=
\{\alpha\in\mathbb N^7:d(\alpha)=m\}
\]
is finite.
Indeed,
\[
\sum_J|J|\alpha_J=m_1+m_2+m_3,
\]
so each component of $\alpha$ is bounded
by $m_1+m_2+m_3$.
Consequently, the range of $\mathcal P_m$
on $H^2_\mu$ is contained in the
finite-dimensional polynomial space
\[
\mathcal H_m
=
\operatorname{span}
\{x^\alpha:\alpha\in\mathcal I_m\}.
\]
Since $\mathcal P_m$ fixes every element
of $\mathcal H_m$, we obtain
\(
\operatorname{ran}\mathcal P_m=\mathcal H_m.
\)
For $m\notin\mathbb N^3$, the projection
$\mathcal P_m$ vanishes on every polynomial
and hence on $H^2_\mu$.
Suppose that
\(
\mathcal Jh=0.
\)
The construction of $\mathcal J$ and
polynomial approximation imply
\[
\mathcal J(\mathcal U_{\boldsymbol\omega}h)
=
(\mathcal Jh)\circ L_{\boldsymbol\omega}.
\]
Hence
\(
\mathcal J(\mathcal U_{\boldsymbol\omega}h)=0
\)
for every $\boldsymbol\omega\in\T^3$.
Using the continuity of $\mathcal J$
and the boundedness of point evaluations,
we obtain
\begin{align*}
(\mathcal J\mathcal P_mh)(\textbf{x})
&=
\int_{\T^3}
\overline{\boldsymbol\omega^m}
(\mathcal Jh)(L_{\boldsymbol\omega}\textbf{x})
\,dm_3(\boldsymbol\omega)\\
&=0.
\end{align*}
Thus
\(
\mathcal J\mathcal P_mh=0
\)
for every $m\in\mathbb Z^3$.
But $\mathcal P_mh$ belongs to the
finite-dimensional polynomial space
$\mathcal H_m$ whenever $m\in\mathbb N^3$.
Since $\mathcal J$ agrees with the usual
holomorphic interpretation of polynomials,
the corresponding polynomial vanishes
identically on the nonempty open set
$\G$.
Therefore
\(
\mathcal P_mh=0
\)
for every $m\in\mathbb N^3$.
The Fourier projections are orthogonal,
and their ranges contain every analytic
monomial. Since the polynomials are dense
in $H^2_\mu$, these ranges have dense
linear span.
Consequently, the vanishing of every
Fourier projection implies
\(
h=0.
\)
Thus $\mathcal J$ is injective.
Let $(p_n)$ converge to $h$ in $H^2_\mu$.
By \eqref{eq:volume-domination},
\[
\|p_n-p_k\|_{A^2_\nu(\G)}
\leq
\sqrt{2}\|p_n-p_k\|_{H^2_\mu}.
\]
Hence $(p_n)$ is Cauchy in the Bergman
space $A^2_\nu(\G)$.
Since the Bergman space is complete,
there exists $g\in A^2_\nu(\G)$ such that
\[
p_n\longrightarrow g
\]
in the Bergman norm.
Convergence in the Bergman norm implies
locally uniform convergence for holomorphic
functions. Therefore
\(
g=\mathcal Jh.
\)
Passing to the limit in
\[
\|p_n\|_{A^2_\nu(\G)}
\leq
\sqrt{2}\|p_n\|_{H^2_\mu}
\]
gives
\[
\|\mathcal Jh\|_{A^2_\nu(\G)}
\leq
\sqrt{2}\|h\|_{H^2_\mu}.
\]
Finally, the injectivity of $\mathcal J$
allows us to identify $H^2_\mu$ with its
holomorphic realization.
For each $\textbf{x}\in\G$, the point
evaluation
\(
E_{\textbf{x}}h=h(\textbf{x})
\)
is bounded by assertion (iii).
Hence $H^2_\mu$ is a reproducing kernel
Hilbert space of holomorphic functions
on $\G$.
\end{proof}

\subsection{Multiplication by coordinate functions}
The holomorphic realization of $H^2_\mu$
allows us to regard the coordinate functions
as natural candidates for bounded
multipliers.
The following proposition establishes
their boundedness and records the action
of their adjoints on reproducing vectors.
These observations will be used in the
operator-theoretic study of the Hardy
space in the subsequent sections.

\begin{prop}\label{prop:Hardy-coordinate-multipliers}
For every nonempty subset $J$ of $I$,
the coordinate function $x_J$ is a bounded
multiplier of $H^2_\mu$.
The multiplication operator
\[
S_J:H^2_\mu\longrightarrow H^2_\mu,
\quad
(S_Jh)(\textbf{x})=x_Jh(\textbf{x}),
\]
is a contraction.
Moreover, if $S_\mu(\cdot,\textbf{y})$
denotes the reproducing vector at
$\textbf{y}\in\G$, then
\[
S_J^*S_\mu(\cdot,\textbf{y})
=
\overline{y_J}
S_\mu(\cdot,\textbf{y}).
\]
In particular, the reproducing vectors
are joint eigenvectors of the adjoints
of the coordinate multiplication operators.
\end{prop}

\begin{proof}
By Proposition \ref{radial},
\(
|x_J|\leq1
\)
on $\Gamma_E$, and hence on $K$.
For every polynomial $p$, we have
\begin{align*}
\|x_Jp\|_{L^2(\mu)}^2
&=
\int_{K}|x_J|^2|p|^2\,d\mu\\
&\leq
\int_{K}|p|^2\,d\mu\\
&=
\|p\|_{L^2(\mu)}^2.
\end{align*}
Since multiplication by $x_J$ preserves
the polynomial algebra, it extends
uniquely to a contraction $S_J$ on
$H^2_\mu$.
By local uniform convergence of polynomial
approximants, this extension agrees with
pointwise multiplication by $x_J$ in
the holomorphic realization.
Adopt the convention that inner products
are linear in the first variable.
For every $h\in H^2_\mu$,
\begin{align*}
\langle h,S_J^*S_\mu(\cdot,\textbf{y})\rangle
&=
\langle S_Jh,S_\mu(\cdot,\textbf{y})\rangle\\
&=
(S_Jh)(\textbf{y})\\
&=
y_Jh(\textbf{y})\\
&=
\langle h,\overline{y_J}
S_\mu(\cdot,\textbf{y})\rangle.
\end{align*}
Since $h$ was arbitrary, the asserted
eigenvector identity follows.
\end{proof}

\begin{rem}
The preceding construction provides a
specific invariant Hardy space on $\G$.
The measure $\mu$ is chosen to ensure
the volume domination estimate, full
support and torus invariance.
No assertion is made that $\mu$ is the
unique invariant boundary measure, or
that the resulting Hardy space coincides
with every other possible Hardy-space
construction on $\G$.
\end{rem}
\section{Multigrading and the Szeg\H{o} kernel}
\label{sec:Szego}
In the preceding section, we constructed a
Hardy space $H^2_\mu$ associated with a
torus-invariant probability measure on the
distinguished boundary of $\G$.
We now investigate the finer structure of
this Hilbert space by exploiting the
natural weighted action of $\T^3$ on $\G$.
For the classical Hardy space on the
polydisc, the standard monomials form
an orthogonal basis with respect to
normalized Haar measure.
The situation for $\G$ is considerably
different. Although the domain has seven
coordinate functions, its natural torus
symmetry is three-dimensional.
Consequently, distinct monomials may
transform according to the same character
of $\T^3$. Such monomials need not be
orthogonal with respect to $\mu$.
This phenomenon leads to a decomposition
of the Hardy space into finite-dimensional
homogeneous subspaces rather than into
one-dimensional monomial spaces.
The Szeg\H{o} kernel can therefore be
described in terms of a family of
finite-dimensional positive definite
moment matrices.

\subsection{Multidegrees and homogeneous subspaces}
Recall that $I=\{1,2,3\}$.
For each nonempty subset $J$ of $I$, let
$\mathbf1_J$ denote its indicator vector
in $\mathbb N^3$.
Thus
\[
\begin{aligned}
\mathbf1_{\{1\}}&=(1,0,0),&
\mathbf1_{\{2\}}&=(0,1,0),
\mathbf1_{\{3\}}&=(0,0,1),&
\mathbf1_{\{1,2\}}&=(1,1,0),\\
\mathbf1_{\{1,3\}}&=(1,0,1),&
\mathbf1_{\{2,3\}}&=(0,1,1),
\mathbf1_I&=(1,1,1).
\end{aligned}
\]
For
\(
\alpha=(\alpha_J)_{\varnothing\neq J\subseteq I}
\in\mathbb N^7,
\)
write
\(
x^\alpha
=
\prod_{\varnothing\neq J\subseteq I}
x_J^{\alpha_J}.
\)
Define the multidegree of $x^\alpha$ by
\begin{equation}\label{eq:multidegree}
d(\alpha)
=
\sum_{\varnothing\neq J\subseteq I}
\alpha_J\mathbf1_J.
\end{equation}
Explicitly,
\[
d(\alpha)
=
\begin{pmatrix}
\alpha_1+\alpha_{12}+\alpha_{13}+\alpha_I\\
\alpha_2+\alpha_{12}+\alpha_{23}+\alpha_I\\
\alpha_3+\alpha_{13}+\alpha_{23}+\alpha_I
\end{pmatrix}.
\]
The multidegree is adapted to the natural
torus action in the sense that
\begin{equation}\label{eq:monomial-transformation}
x^\alpha(L_{\boldsymbol\omega}\textbf{x})
=
\boldsymbol\omega^{d(\alpha)}
x^\alpha.
\end{equation}
For every $m\in\mathbb N^3$, define
\[
\mathcal I_m
=
\{\alpha\in\mathbb N^7:d(\alpha)=m\}
\quad\text{
and}\quad
\mathcal H_m
=
\operatorname{span}
\{x^\alpha:\alpha\in\mathcal I_m\}.
\]
The space $\mathcal H_m$ will be called
the homogeneous subspace of multidegree
$m$.
We first establish the finite-dimensionality
of these subspaces. This property is
essential for reducing the kernel computation
to finite-dimensional linear algebra.

\begin{lem}\label{lem:finite-weight-spaces}
For every $m\in\mathbb N^3$, the index set
$\mathcal I_m$ is finite.
Moreover,
\(
\dim\mathcal H_m=|\mathcal I_m|.
\)
In particular,
\(
\mathcal H_{(0,0,0)}=\mathbb C1.
\)
\end{lem}

\begin{proof}
Let $m=(m_1,m_2,m_3)\in\mathbb N^3$
and let $\alpha\in\mathcal I_m$.
By the definition of multidegree,
\[
m_1+m_2+m_3
=
\sum_{\varnothing\neq J\subseteq I}
|J|\alpha_J.
\]
Since $|J|\geq1$, we obtain
\[
\sum_{\varnothing\neq J\subseteq I}
\alpha_J
\leq m_1+m_2+m_3.
\]
Thus every component of $\alpha$ is
bounded above by $m_1+m_2+m_3$.
There are only finitely many such
multi-indices, and hence $\mathcal I_m$
is finite.
Suppose that
\[
\sum_{\alpha\in\mathcal I_m}
c_\alpha x^\alpha=0
\]
in $H^2_\mu$.
By the volume domination inequality,
\[
\int_{\G}
\left|
\sum_{\alpha\in\mathcal I_m}
c_\alpha x^\alpha
\right|^2
\,d\nu=0.
\]
Since the integrand is the squared
modulus of a holomorphic polynomial,
the polynomial vanishes identically
on $\G$.
The domain $\G$ is a nonempty open
subset of $\mathbb C^7$. Therefore the
linear independence of distinct monomials
gives
\[
c_\alpha=0,\quad \alpha\in\mathcal I_m.
\]
Hence the monomials indexed by
$\mathcal I_m$ form a basis of
$\mathcal H_m$, and
\(
\dim\mathcal H_m=|\mathcal I_m|.
\)
Finally, if $d(\alpha)=(0,0,0)$, then
\[
\sum_J|J|\alpha_J=0.
\]
Since all $\alpha_J$ are nonnegative,
this implies $\alpha=0$.
Therefore
\(
\mathcal H_{(0,0,0)}=\mathbb C1.
\)
\end{proof}

\subsection{Orthogonal decomposition of the Hardy space}
The torus invariance of $\mu$ implies that
monomials transforming according to
different characters of $\T^3$ are
orthogonal.
The resulting decomposition is the
analogue of the usual homogeneous
decomposition of a Hardy space on a
circular domain, but it records the
finer three-component multidegree.

\begin{thm}\label{thm:Hardy-multigrading}
The Hardy space $H^2_\mu$ admits the
orthogonal decomposition
\begin{equation}\label{eq:Hardy-multigrading}
H^2_\mu
=
\bigoplus_{m\in\mathbb N^3}\mathcal H_m.
\end{equation}
For every $m\in\mathbb N^3$, the orthogonal
projection onto $\mathcal H_m$ is given by
\begin{equation}\label{eq:Fourier-projection}
(\mathcal P_mh)(\textbf{x})
=
\int_{\T^3}
\overline{\boldsymbol\omega^m}
h(L_{\boldsymbol\omega}\textbf{x})
\,dm_3(\boldsymbol\omega).
\end{equation}
Consequently, every $h\in H^2_\mu$ admits
a unique expansion
\[
h=\sum_{m\in\mathbb N^3}h_m,
\quad h_m\in\mathcal H_m,
\]
which converges in the Hardy-space norm
and locally uniformly on $\G$.
Moreover,
\[
\|h\|_{H^2_\mu}^2
=
\sum_{m\in\mathbb N^3}
\|h_m\|_{H^2_\mu}^2.
\]
\end{thm}

\begin{proof}
Let $\alpha,\beta\in\mathbb N^7$ satisfy
\[
d(\alpha)=m,\quad d(\beta)=n.
\]
By the invariance of $\mu$ and
\eqref{eq:monomial-transformation},
\begin{align*}
\langle x^\alpha,x^\beta\rangle
&=
\int_{K}
x^\alpha\overline{x^\beta}\,d\mu\\
&=
\int_{K}
x^\alpha(L_{\boldsymbol\omega}\textbf{x})
\overline{
x^\beta(L_{\boldsymbol\omega}\textbf{x})}
\,d\mu(\textbf{x})\\
&=
\boldsymbol\omega^{m-n}
\langle x^\alpha,x^\beta\rangle.
\end{align*}
If $m\neq n$, then the character
$\boldsymbol\omega^{m-n}$ is nontrivial.
Hence there exists
$\boldsymbol\omega\in\T^3$ such that
\[
\boldsymbol\omega^{m-n}\neq1.
\]
It follows that
\(
\langle x^\alpha,x^\beta\rangle=0.
\)
Consequently,
\(
\mathcal H_m\perp\mathcal H_n, m\neq n.
\)
By Lemma \ref{lem:finite-weight-spaces},
every $\mathcal H_m$ is finite-dimensional
and hence closed.
Every polynomial is a finite sum of
elements of the spaces $\mathcal H_m$.
Since the polynomials are dense in
$H^2_\mu$, the orthogonal sum of these
spaces is all of $H^2_\mu$.
Thus
\[
H^2_\mu
=
\bigoplus_{m\in\mathbb N^3}\mathcal H_m.
\]
The formula for $\mathcal P_m$ follows
from the Fourier projection construction
in Theorem \ref{thm:Hardy-realization}.
Indeed,
\[
\mathcal P_mx^\alpha
=
\begin{cases}
x^\alpha,&d(\alpha)=m,\\
0,&d(\alpha)\neq m.
\end{cases}
\]
Therefore $\mathcal P_m$ is the
orthogonal projection onto $\mathcal H_m$.
By the orthogonal decomposition,
\[
h=\sum_{m\in\mathbb N^3}\mathcal P_mh
\]
in the Hardy-space norm.
The uniqueness of the expansion follows
from orthogonality.
Moreover, Parseval's identity gives
\[
\|h\|_{H^2_\mu}^2
=
\sum_{m\in\mathbb N^3}
\|\mathcal P_mh\|_{H^2_\mu}^2.
\]
Finally, Theorem \ref{thm:Hardy-realization}
shows that convergence in the Hardy-space
norm implies locally uniform convergence
on $\G$.
This completes the proof.
\end{proof}

\subsection{The multigraded Hilbert series}
The homogeneous subspaces have dimensions
that depend only on the combinatorics of
the multidegree map, rather than on the
particular choice of the boundary measure.
It is therefore natural to encode these
dimensions by a multivariable generating
function.
The following result gives an explicit
rational expression for this generating
function.
\begin{cor}\label{cor:Hilbert-series}
Let
\(
N_m=\dim\mathcal H_m.
\)
Then
\begin{equation}\label{eq:Hilbert-series}
\sum_{m\in\mathbb N^3}
N_m\textbf{z}^m
=
\prod_{\varnothing\neq J\subseteq I}
(1-z_J)^{-1}.
\end{equation}
Equivalently,
\[
\sum_{m\in\mathbb N^3}N_m\textbf{z}^m
=
\frac{1}{
\begin{aligned}
(1-z_1)(1-z_2)(1-z_3)
(1-z_1z_2)(1-z_1z_3)(1-z_2z_3)
(1-z_1z_2z_3)
\end{aligned}
}.
\]
The identity holds as a formal power
series and as an identity of holomorphic
functions on $\D^3$.
\end{cor}

\begin{proof}
By Lemma \ref{lem:finite-weight-spaces},
\(
N_m=|\mathcal I_m|.
\)
Consequently,
\begin{align*}
\sum_{m\in\mathbb N^3}
N_m\textbf{z}^m
&=
\sum_{\alpha\in\mathbb N^7}
\textbf{z}^{d(\alpha)}\\
&=
\sum_{\alpha\in\mathbb N^7}
\prod_{\varnothing\neq J\subseteq I}
z_J^{\alpha_J}\\
&=
\prod_{\varnothing\neq J\subseteq I}
\left(\sum_{k=0}^{\infty}z_J^k\right)\\
&=
\prod_{\varnothing\neq J\subseteq I}
\frac{1}{1-z_J}.
\end{align*}
The formal power-series identity follows
from the finite-dimensionality of each
weight space.
If $\textbf{z}\in\D^3$, then $|z_J|<1$
for every nonempty subset $J$ of $I$.
Hence each geometric series converges
absolutely, proving the analytic identity.
\end{proof}
The preceding generating function can
also be used to obtain a direct counting
formula for the dimension of an arbitrary
homogeneous subspace.
Such a formula is useful when constructing
the finite-dimensional moment matrices
appearing in the Szeg\H{o} kernel.

\begin{prop}\label{prop:weight-dimension-formula}
Let $m=(m_1,m_2,m_3)\in\mathbb N^3$.
Then $N_m$ is equal to the number of
quadruples $(a,b,c,d)\in\mathbb N^4$
satisfying
\[
a+b+d\leq m_1,
~~
a+c+d\leq m_2,~~\text{
and}~~
b+c+d\leq m_3.
\]
In particular,
\begin{align*}
N_m
=
\sum_{d=0}^{\min\{m_1,m_2,m_3\}}
\sum_{a=0}^{\min\{m_1-d,m_2-d\}}
\sum_{b=0}^{\min\{m_1-d-a,m_3-d\}}
\left(
1+\min\{m_2-d-a,m_3-d-b\}
\right).
\end{align*}
\end{prop}

\begin{proof}
Write
\(
a=\alpha_{12},
b=\alpha_{13},
c=\alpha_{23},
d=\alpha_I.
\)
The equation $d(\alpha)=m$ is equivalent
to
\[
\alpha_1=m_1-a-b-d,
\quad
\alpha_2=m_2-a-c-d,
\quad\text{
and}\quad
\alpha_3=m_3-b-c-d.
\]
Thus the nonnegativity of the seven
components of $\alpha$ is equivalent
to the stated inequalities.

Conversely, every quadruple satisfying
these inequalities determines a unique
multi-index $\alpha\in\mathcal I_m$.
This proves the counting interpretation.
For fixed $d$, the admissible values
of $a$ satisfy
\[
0\leq a\leq\min\{m_1-d,m_2-d\}.
\]
For fixed $d$ and $a$, the admissible
values of $b$ satisfy
\[
0\leq b\leq
\min\{m_1-d-a,m_3-d\}.
\]
Finally, for fixed $d,a,b$, the admissible
values of $c$ satisfy
\[
0\leq c\leq
\min\{m_2-d-a,m_3-d-b\}.
\]
The number of such values is
\[
1+\min\{m_2-d-a,m_3-d-b\}.
\]
Summing over the admissible values of
$d,a,b$ gives the asserted formula.
\end{proof}

\subsection{Moment matrices associated with the homogeneous subspaces}
The orthogonal decomposition established
above reduces the computation of the
Szeg\H{o} kernel to the computation of
the reproducing kernels of the spaces
$\mathcal H_m$.
Since distinct monomials belonging to
the same homogeneous subspace need not
be orthogonal, their inner products
must be recorded in a finite-dimensional
Gram matrix.
For each $m\in\mathbb N^3$, choose an
ordering
\(
\mathcal I_m
=
\{\alpha^{(1)},\ldots,\alpha^{(N_m)}\}.
\)
Define the row vector
\[
p_m(\textbf{x})
=
\begin{pmatrix}
x^{\alpha^{(1)}}&
\cdots&
x^{\alpha^{(N_m)}}
\end{pmatrix}.
\]
The associated moment matrix is defined by
\begin{equation}\label{eq:Hardy-moment-matrix}
A_m
=
\int_{K}
p_m(\textbf{x})^*p_m(\textbf{x})
\,d\mu(\textbf{x}).
\end{equation}
Thus
\[
(A_m)_{ij}
=
\int_{K}
\overline{x^{\alpha^{(i)}}}
x^{\alpha^{(j)}}
\,d\mu(\textbf{x}).
\]
The following lemma establishes the
strict positivity of these matrices,
which is essential for the kernel
representation.

\begin{lem}\label{lem:positive-Hardy-moments}
For every $m\in\mathbb N^3$, the matrix
$A_m$ is Hermitian and positive definite.
In particular, $A_m$ is invertible.
\end{lem}

\begin{proof}
The definition immediately gives
\(
A_m^*=A_m.
\)
For every column vector
$\mathbf c\in\mathbb C^{N_m}$,
\begin{align*}
\mathbf c^*A_m\mathbf c
&=
\int_{K}
\mathbf c^*p_m(\textbf{x})^*
p_m(\textbf{x})\mathbf c
\,d\mu(\textbf{x})\\
&=
\int_{K}
|p_m(\textbf{x})\mathbf c|^2
\,d\mu(\textbf{x}).
\end{align*}
Hence $A_m$ is positive semidefinite.
Suppose that
\(
\mathbf c^*A_m\mathbf c=0.
\)
Then the polynomial
$p_m(\textbf{x})\mathbf c$ has zero
Hardy norm.
By the volume domination inequality,
\[
\int_{\G}
|p_m(\textbf{x})\mathbf c|^2
\,d\nu(\textbf{x})=0.
\]
Consequently,
\(
p_m(\textbf{x})\mathbf c=0,
 \textbf{x}\in\G.
\)
Since the components of $p_m$ are
distinct monomials, their linear
independence implies $\mathbf c=0$.
Thus
\(
\mathbf c^*A_m\mathbf c>0
\)
for every nonzero $\mathbf c$, proving
that $A_m$ is positive definite.
\end{proof}
The positive definite square root of
$A_m$ provides a convenient method for
orthonormalizing the monomial basis of
$\mathcal H_m$.
In particular, the reproducing kernel
of each homogeneous subspace admits
an explicit finite-dimensional
representation.

\begin{prop}\label{prop:homogeneous-kernel}
For every $m\in\mathbb N^3$, the
components of the row vector
\[
q_m(\textbf{x})
=
p_m(\textbf{x})A_m^{-1/2}
\]
form an orthonormal basis of
$\mathcal H_m$.
Moreover, the reproducing kernel of
$\mathcal H_m$ is
\begin{equation}\label{eq:homogeneous-kernel}
S_m(\textbf{x},\textbf{y})
=
p_m(\textbf{x})A_m^{-1}p_m(\textbf{y})^*.
\end{equation}
\end{prop}

\begin{proof}
By Lemma \ref{lem:positive-Hardy-moments},
the matrix $A_m^{-1/2}$ exists and is
invertible.
Consequently, the components of $q_m$
form a basis of $\mathcal H_m$.
Furthermore,
\begin{align*}
\int_{K}
q_m(\textbf{x})^*q_m(\textbf{x})
\,d\mu(\textbf{x})
&=
A_m^{-1/2}
\left(
\int_{K}
p_m(\textbf{x})^*p_m(\textbf{x})
\,d\mu(\textbf{x})
\right)
A_m^{-1/2}\\
&=
A_m^{-1/2}A_mA_m^{-1/2}\\
&=
I_{N_m}.
\end{align*}
Thus the components of $q_m$ form
an orthonormal basis.
Writing
\[
q_m=(q_{m,1},\ldots,q_{m,N_m}),
\]
the reproducing kernel of $\mathcal H_m$
is given by
\begin{align*}
S_m(\textbf{x},\textbf{y})
&=
\sum_{j=1}^{N_m}
q_{m,j}(\textbf{x})
\overline{q_{m,j}(\textbf{y})}\\
&=
q_m(\textbf{x})q_m(\textbf{y})^*\\
&=
p_m(\textbf{x})A_m^{-1}p_m(\textbf{y})^*.
\end{align*}
This proves the assertion.
\end{proof}

\subsection{A moment-matrix representation of the Szeg\H{o} kernel}
We are now in a position to establish
the principal result of this section.
The orthogonal decomposition of $H^2_\mu$
and the finite-dimensional kernel formula
suggest that the Szeg\H{o} kernel should
be obtained by summing the reproducing
kernels of the homogeneous subspaces.
In addition to identifying this sum,
it is necessary to establish its
convergence on the whole domain.
The boundedness of point evaluations,
together with the local continuity of
the reproducing vectors, provides the
required convergence.

\begin{thm}\label{thm:Szego-kernel}
The Szeg\H{o} kernel of $H^2_\mu$ is
given by
\begin{equation}\label{eq:Szego-kernel}
S_\mu(\textbf{x},\textbf{y})
=
\sum_{m\in\mathbb N^3}
p_m(\textbf{x})A_m^{-1}p_m(\textbf{y})^*,
\qquad \textbf{x},\textbf{y}\in\G.
\end{equation}
The series converges absolutely and
locally uniformly on $\G\times\G$.
Moreover, $S_\mu$ is holomorphic in
its first variable and antiholomorphic
in its second variable.
For every $h\in H^2_\mu$ and
$\textbf{y}\in\G$,
\[
h(\textbf{y})
=
\langle h,S_\mu(\cdot,\textbf{y})\rangle_{H^2_\mu}.
\]
\end{thm}

\begin{proof}
By Theorem \ref{thm:Hardy-multigrading},
\[
H^2_\mu
=
\bigoplus_{m\in\mathbb N^3}\mathcal H_m.
\]
For each $m$, let
\(
\{q_{m,j}:1\leq j\leq N_m\}
\)
be the orthonormal basis of $\mathcal H_m$
constructed in
Proposition \ref{prop:homogeneous-kernel}.
Then
\[
\{q_{m,j}:m\in\mathbb N^3,\,
1\leq j\leq N_m\}
\]
is an orthonormal basis of $H^2_\mu$.
Fix $\textbf{y}\in\G$.
Since point evaluation at $\textbf{y}$
is bounded, the Riesz representation
theorem gives a unique vector
$S_{\textbf{y}}\in H^2_\mu$ such that
\[
h(\textbf{y})
=
\langle h,S_{\textbf{y}}\rangle
\]
for every $h\in H^2_\mu$.
In particular,
\[
\langle q_{m,j},S_{\textbf{y}}\rangle
=
q_{m,j}(\textbf{y}).
\]
Using the convention that the inner
product is linear in the first variable,
the orthonormal expansion of
$S_{\textbf{y}}$ is
\[
S_{\textbf{y}}
=
\sum_{m\in\mathbb N^3}
\sum_{j=1}^{N_m}
\overline{q_{m,j}(\textbf{y})}q_{m,j}.
\]
This series converges in the Hardy-space
norm.
Since point evaluation at $\textbf{x}$
is bounded, we obtain
\begin{align*}
S_\mu(\textbf{x},\textbf{y})
&=
S_{\textbf{y}}(\textbf{x})\\
&=
\sum_{m\in\mathbb N^3}
\sum_{j=1}^{N_m}
q_{m,j}(\textbf{x})
\overline{q_{m,j}(\textbf{y})}.
\end{align*}
By Proposition \ref{prop:homogeneous-kernel},
\[
\sum_{j=1}^{N_m}
q_{m,j}(\textbf{x})
\overline{q_{m,j}(\textbf{y})}
=
p_m(\textbf{x})A_m^{-1}p_m(\textbf{y})^*.
\]
Consequently,
\[
S_\mu(\textbf{x},\textbf{y})
=
\sum_{m\in\mathbb N^3}
p_m(\textbf{x})A_m^{-1}p_m(\textbf{y})^*.
\]
By Theorem \ref{thm:Hardy-realization},
point evaluations are uniformly bounded
on compact subsets of $\G$.
Fix $\textbf{x}_0\in\G$ and choose
$r>0$ such that
\(
\overline{B(\textbf{x}_0,2r)}\subseteq\G.
\)
There exists a constant $M>0$ such that
\[
\sup_{\textbf{x}\in
\overline{B(\textbf{x}_0,2r)}}
|h(\textbf{x})|
\leq M\|h\|_{H^2_\mu}.
\]
By the Cauchy estimates, there exists
$C>0$ such that
\[
\sup_{\textbf{x}\in B(\textbf{x}_0,r)}
\|\nabla h(\textbf{x})\|
\leq C\|h\|_{H^2_\mu}.
\]
Consequently, for
$\textbf{x},\textbf{y}\in B(\textbf{x}_0,r)$,
\[
|h(\textbf{x})-h(\textbf{y})|
\leq
C\|\textbf{x}-\textbf{y}\|
\|h\|_{H^2_\mu}.
\]
Taking the supremum over all $h$ with
$\|h\|_{H^2_\mu}\leq1$ gives
\[
\|E_{\textbf{x}}-E_{\textbf{y}}\|
\leq
C\|\textbf{x}-\textbf{y}\|.
\]
Thus the point-evaluation functionals
depend continuously on the point in
the operator norm.
By the Riesz representation theorem,
the reproducing vectors also depend
continuously on the point in the
Hilbert-space norm.
Therefore
\[
S_\mu(\textbf{x},\textbf{x})
=
\|S_{\textbf{x}}\|_{H^2_\mu}^2
\]
is continuous on $\G$.
For $N\geq0$, define
\[
D_N(\textbf{x})
=
\sum_{\substack{m\in\mathbb N^3\\
m_1+m_2+m_3\leq N}}
S_m(\textbf{x},\textbf{x}).
\]
Every summand is nonnegative, and
Parseval's identity gives
\[
D_N(\textbf{x})
\uparrow
S_\mu(\textbf{x},\textbf{x}).
\]
Since each $D_N$ is continuous and
the limiting function is continuous,
Dini's theorem implies uniform
convergence on every compact subset
of $\G$.
By the Cauchy--Schwarz inequality,
\[
|S_m(\textbf{x},\textbf{y})|^2
\leq
S_m(\textbf{x},\textbf{x})
S_m(\textbf{y},\textbf{y}).
\]
Writing $|m|=m_1+m_2+m_3$, we obtain
\begin{align*}
&\sum_{|m|>N}
|S_m(\textbf{x},\textbf{y})|\\
&\leq
\left(
\sum_{|m|>N}
S_m(\textbf{x},\textbf{x})
\right)^{1/2}
\left(
\sum_{|m|>N}
S_m(\textbf{y},\textbf{y})
\right)^{1/2}.
\end{align*}
The diagonal tails converge uniformly
to zero on compact subsets of $\G$.
Therefore the series
\(
\sum_{m\in\mathbb N^3}
S_m(\textbf{x},\textbf{y})
\)
converges absolutely and locally
uniformly on $\G\times\G$.
Finally, every summand is holomorphic
in $\textbf{x}$ and antiholomorphic
in $\textbf{y}$.
The locally uniform convergence implies
that the limiting kernel has the same
properties.
This completes the proof.
\end{proof}

\subsection{Normalization and transformation properties}
The constant homogeneous subspace and
the torus action yield several useful
properties of the Szeg\H{o} kernel.
In particular, the normalization of
$\mu$ as a probability measure determines
the reproducing vector at the origin.
\begin{cor}\label{cor:Szego-origin}
For every $\textbf{x}\in\G$,
\(
S_\mu(\textbf{x},\textbf{0})=1.
\)
Consequently,
\(
S_\mu(\textbf{0},\textbf{0})=1.
\)
Moreover, for every $h\in H^2_\mu$,
\[
h(\textbf{0})
=
\int_{K}h\,d\mu.
\]
\end{cor}

\begin{proof}
By Lemma \ref{lem:finite-weight-spaces},
\(
\mathcal H_{(0,0,0)}=\mathbb C1.
\)
Since $\mu$ is a probability measure,
\[
A_{(0,0,0)}=\int_{K}1\,d\mu=1.
\]
Every nonconstant monomial vanishes
at the origin. Hence
\(
p_m(\textbf{0})=0
\)
whenever $m\neq(0,0,0)$.
The kernel representation in
Theorem \ref{thm:Szego-kernel} therefore
gives
\(
S_\mu(\textbf{x},\textbf{0})=1.
\)
The reproducing property yields
\[
h(\textbf{0})
=
\langle h,1\rangle_{H^2_\mu}
=
\int_{K}h\,d\mu.
\]
\end{proof}
The torus invariance of the measure is
also reflected in the transformation
properties of the homogeneous kernels.
More precisely, each homogeneous kernel
transforms according to the character
determined by its multidegree.
\begin{prop}\label{prop:Szego-invariance}
For every $m\in\mathbb N^3$ and
$\boldsymbol\omega,\boldsymbol\eta\in\T^3$,
\[
S_m(L_{\boldsymbol\omega}\textbf{x},
    L_{\boldsymbol\eta}\textbf{y})
=
\boldsymbol\omega^m
\overline{\boldsymbol\eta^m}
S_m(\textbf{x},\textbf{y}).
\]
Consequently,
\[
S_\mu(L_{\boldsymbol\omega}\textbf{x},
      L_{\boldsymbol\omega}\textbf{y})
=
S_\mu(\textbf{x},\textbf{y}).
\]
\end{prop}

\begin{proof}
Every component of $p_m$ has
multidegree $m$.
Therefore
\(
p_m(L_{\boldsymbol\omega}\textbf{x})
=
\boldsymbol\omega^m p_m(\textbf{x}).
\)
It follows that
\begin{align*}
&S_m(L_{\boldsymbol\omega}\textbf{x},
     L_{\boldsymbol\eta}\textbf{y})\\
&=
p_m(L_{\boldsymbol\omega}\textbf{x})
A_m^{-1}
p_m(L_{\boldsymbol\eta}\textbf{y})^*\\
&=
\boldsymbol\omega^m
\overline{\boldsymbol\eta^m}
p_m(\textbf{x})A_m^{-1}p_m(\textbf{y})^*\\
&=
\boldsymbol\omega^m
\overline{\boldsymbol\eta^m}
S_m(\textbf{x},\textbf{y}).
\end{align*}
Taking $\boldsymbol\eta=\boldsymbol\omega$
and using
$|\boldsymbol\omega^m|=1$, we obtain
\[
S_m(L_{\boldsymbol\omega}\textbf{x},
    L_{\boldsymbol\omega}\textbf{y})
=
S_m(\textbf{x},\textbf{y}).
\]
Summing over $m$ and applying
Theorem \ref{thm:Szego-kernel} proves
the second assertion.
\end{proof}

\subsection{Comparison with the Bergman kernel}
The continuous embedding of $H^2_\mu$
into the normalized Bergman space
$A^2_\nu(\G)$ yields a comparison
between the corresponding reproducing
kernels.
The resulting comparison is stronger
than a pointwise inequality on the
diagonal: it holds in the sense of
positive semidefinite kernels.
\begin{thm}\label{thm:Szego-Bergman-comparison}
Let $K_\nu$ denote the Bergman kernel
of $A^2_\nu(\G)$.
Then
\(
2K_\nu-S_\mu
\)
is a positive semidefinite kernel on
$\G$.
In particular,
\[
S_\mu(\textbf{x},\textbf{x})
\leq
2K_\nu(\textbf{x},\textbf{x}),
\quad \textbf{x}\in\G.
\]
If $K_{\G}$ denotes the Bergman kernel
associated with the unnormalized
Lebesgue volume measure $dV$, then
\[
2\operatorname{Vol}(\G)K_{\G}-S_\mu
\]
is a positive semidefinite kernel.
\end{thm}

\begin{proof}
By Theorem \ref{thm:Hardy-realization},
the inclusion
\(
\mathcal J:H^2_\mu\longrightarrow A^2_\nu(\G)
\)
is bounded and satisfies
\(
\|\mathcal J\|\leq\sqrt{2}.
\)
For $\textbf{y}\in\G$, let
\(
K_{\textbf{y}}
=
K_\nu(\cdot,\textbf{y})
\)
and
\(
S_{\textbf{y}}
=
S_\mu(\cdot,\textbf{y})
\)
denote the corresponding reproducing
vectors.
For every $h\in H^2_\mu$,
\begin{align*}
\langle h,\mathcal J^*K_{\textbf{y}}\rangle
&=
\langle\mathcal Jh,K_{\textbf{y}}\rangle\\
&=
h(\textbf{y})\\
&=
\langle h,S_{\textbf{y}}\rangle.
\end{align*}
Therefore
\(
\mathcal J^*K_{\textbf{y}}=S_{\textbf{y}}.
\)
Let $\textbf{y}_1,\ldots,\textbf{y}_n\in\G$
and $c_1,\ldots,c_n\in\mathbb C$.
Then
\begin{align*}
\left\|
\sum_{j=1}^{n}c_jS_{\textbf{y}_j}
\right\|_{H^2_\mu}^2
&=
\left\|
\mathcal J^*
\sum_{j=1}^{n}c_jK_{\textbf{y}_j}
\right\|_{H^2_\mu}^2\\
&\leq
2\left\|
\sum_{j=1}^{n}c_jK_{\textbf{y}_j}
\right\|_{A^2_\nu(\G)}^2.
\end{align*}
This inequality is precisely the
positive semidefiniteness of the
kernel $2K_\nu-S_\mu$.
Taking $n=1$ proves the diagonal
inequality.
Finally, since
\[
d\nu
=
\frac{dV}{\operatorname{Vol}(\G)},
\]
the corresponding Bergman kernels
satisfy
\[
K_\nu
=
\operatorname{Vol}(\G)K_{\G}.
\]
Substituting this identity proves the
last assertion.
\end{proof}

\subsection{Explicit examples of homogeneous moment matrices}
We conclude this section with several
examples illustrating the structure
of the homogeneous subspaces and their
associated moment matrices.
These examples demonstrate that even
for relatively small multidegrees,
the Szeg\H{o} kernel involves genuinely
matrix-valued moments.

\begin{ex}\label{ex:single-weight}
For $m=(k,0,0)$, where $k\in\mathbb N$,
we have
\[
\mathcal H_{(k,0,0)}
=
\operatorname{span}\{x_1^k\}.
\]
The corresponding moment matrix is
the scalar
\[
A_{(k,0,0)}
=
\int_{K}|x_1|^{2k}\,d\mu.
\]
Hence
\[
S_{(k,0,0)}(\textbf{x},\textbf{y})
=
\frac{x_1^k\overline{y_1}^{\,k}}
{\displaystyle\int_{K}|x_1|^{2k}\,d\mu}.
\]
Analogous formulas hold for the weights
$(0,k,0)$ and $(0,0,k)$.
\end{ex}
The next example gives the first
nontrivial matrix-valued moment.

\begin{ex}\label{ex:double-weight}
For $m=(1,1,0)$,
\(
\mathcal H_m
=
\operatorname{span}\{x_1x_2,x_{12}\}.
\)
Choose
\(
p_m(\textbf{x})
=
\begin{pmatrix}
x_1x_2&x_{12}
\end{pmatrix}.
\)
Put
\[
a=\int_{K}|x_1x_2|^2\,d\mu,
\quad
b=\int_{K}\overline{x_1x_2}x_{12}\,d\mu,
\quad \text{
and}
\quad
c=\int_{K}|x_{12}|^2\,d\mu.
\]
Then
\(
A_m
=
\begin{pmatrix}
a&b\\
\bar b&c
\end{pmatrix}.
\)
By Lemma \ref{lem:positive-Hardy-moments},
\(
a>0, c>0,ac-|b|^2>0.
\)
Consequently,
\[
A_m^{-1}
=
\frac{1}{ac-|b|^2}
\begin{pmatrix}
c&-b\\
-\bar b&a
\end{pmatrix}.
\]
The homogeneous kernel is therefore
given explicitly by
\begin{align*}
S_m(\textbf{x},\textbf{y})
=
\frac{1}{ac-|b|^2}
\Big(
cx_1x_2\overline{y_1y_2}
-bx_1x_2\overline{y_{12}}
-\bar b x_{12}\overline{y_1y_2}
+ax_{12}\overline{y_{12}}
\Big).
\end{align*}
Thus the monomials $x_1x_2$ and $x_{12}$
are orthogonal if and only if $b=0$.
Torus invariance alone does not force
this mixed moment to vanish.
\end{ex}
The multidegree $(1,1,1)$ is particularly
important because it contains the
highest-order coordinate $t$ together
with products of complementary
coordinates.
The reflection identities on $K$
simplify several entries of the
corresponding moment matrix.

\begin{ex}\label{ex:triple-weight}
For $m=(1,1,1)$,
\(
\mathcal H_m
=
\operatorname{span}
\{x_1x_2x_3,x_1x_{23},x_2x_{13},
x_3x_{12},t\}.
\)
Thus
\(
N_m=5.
\)
Choose
\(
p_m(\textbf{x})
=
\begin{pmatrix}
x_1x_2x_3
x_1x_{23}
x_2x_{13}
x_3x_{12}
t
\end{pmatrix}.
\)
On $K$, the reflection identities give
\[
x_1x_{23}=t|x_1|^2,
\quad
x_2x_{13}=t|x_2|^2,
\quad\text{
and}\quad
x_3x_{12}=t|x_3|^2.
\]
Since $|t|=1$ on $K$, put
\(
\xi=\bar t x_1x_2x_3,
u_j=|x_j|^2,j=1,2,3.
\)
Then, on $K$,
\[
p_m(\textbf{x})
=
t
\begin{pmatrix}
\xi&u_1&u_2&u_3&1
\end{pmatrix}.
\]
Writing
\(
\mathbb E_\mu[g]=\int_{K}g\,d\mu,
\)
the moment matrix becomes
\[
A_m=
\begin{pmatrix}
\mathbb E_\mu|\xi|^2&
\mathbb E_\mu(\bar\xi u_1)&
\mathbb E_\mu(\bar\xi u_2)&
\mathbb E_\mu(\bar\xi u_3)&
\mathbb E_\mu\bar\xi\\
\mathbb E_\mu(u_1\xi)&
\mathbb E_\mu u_1^2&
\mathbb E_\mu(u_1u_2)&
\mathbb E_\mu(u_1u_3)&
\mathbb E_\mu u_1\\
\mathbb E_\mu(u_2\xi)&
\mathbb E_\mu(u_1u_2)&
\mathbb E_\mu u_2^2&
\mathbb E_\mu(u_2u_3)&
\mathbb E_\mu u_2\\
\mathbb E_\mu(u_3\xi)&
\mathbb E_\mu(u_1u_3)&
\mathbb E_\mu(u_2u_3)&
\mathbb E_\mu u_3^2&
\mathbb E_\mu u_3\\
\mathbb E_\mu\xi&
\mathbb E_\mu u_1&
\mathbb E_\mu u_2&
\mathbb E_\mu u_3&
1
\end{pmatrix}.
\]
In particular, the lower-right
$4\times4$ principal block is determined
entirely by the first and second moments
of the real-valued functions
$|x_1|^2,|x_2|^2,|x_3|^2$.
The remaining entries involve the
mixed moments of $\xi$ with these
functions.
Thus the distinguished-boundary
reflection identities substantially
reduce the complexity of the moment
matrix.
\end{ex}

\subsection{A shift relation for the moment matrices}
The highest-order coordinate $t$ plays
a distinguished role in the geometry
of $K$.
Since $|t|=1$ on $K$, multiplication
by $t$ preserves the Hardy norm.
Furthermore, it increases every
component of the multidegree by one.
These observations imply a compatibility
relation between moment matrices of
successive multidegrees.

\begin{prop}\label{prop:moment-shift-relation}
Put $\mathbf e=(1,1,1)$.
For every $m\in\mathbb N^3$, multiplication
by $t$ defines an isometric embedding
\[
M_t:\mathcal H_m\longrightarrow
\mathcal H_{m+\mathbf e}.
\]
Moreover, if the monomials in
$p_{m+\mathbf e}$ are ordered so that
the monomials occurring in $tp_m$
appear first, then $A_m$ is a principal
submatrix of $A_{m+\mathbf e}$.
In particular,
\(
N_{m+\mathbf e}\geq N_m.
\)
\end{prop}

\begin{proof}
Since $t$ has multidegree $\mathbf e$,
we have
\(
t\mathcal H_m\subseteq
\mathcal H_{m+\mathbf e}.
\)
Moreover, for every $h\in\mathcal H_m$,
\begin{align*}
\|th\|_{H^2_\mu}^2
&=
\int_{K}|t|^2|h|^2\,d\mu\\
&=
\int_{K}|h|^2\,d\mu\\
&=
\|h\|_{H^2_\mu}^2.
\end{align*}
Thus multiplication by $t$ is an
isometric embedding.
The Gram matrix of the monomials
occurring in $tp_m$ is
\begin{align*}
\int_{K}
(tp_m(\textbf{x}))^*
(tp_m(\textbf{x}))
\,d\mu(\textbf{x})
&=
\int_{K}
|t|^2p_m(\textbf{x})^*p_m(\textbf{x})
\,d\mu(\textbf{x})\\
&=
A_m.
\end{align*}
Hence $A_m$ is the principal submatrix
of $A_{m+\mathbf e}$ corresponding to
these monomials.
Finally, the isometric embedding gives
\[
\dim\mathcal H_m
\leq
\dim\mathcal H_{m+\mathbf e},
\]
which proves the last assertion.
\end{proof}

\begin{rem}
The moment-matrix representation of
the Szeg\H{o} kernel reveals two
distinct features of the Hardy space
associated with $\G$.
First, the three-dimensional torus
action produces homogeneous subspaces
whose dimensions can be greater than
one. Consequently, the kernel cannot
in general be obtained merely by
normalizing individual monomials.
Second, the reflection identities on
the distinguished boundary impose
relations among the moment matrices.
In particular, the unimodularity of
the highest-order coordinate produces
the shift compatibility established
in Proposition \ref{prop:moment-shift-relation}.
These properties will be useful in
the subsequent study of the Wold
decomposition of the highest-order
coordinate multiplier and the
Brown--Halmos characterization of
Toeplitz operators.
The formula in Theorem \ref{thm:Szego-kernel}
is an exact, convergent representation
of the Szeg\H{o} kernel. An evaluated
closed-form expression would require
further information about the specific
boundary measure and its moments.
\end{rem}
\section{The Bergman space and its kernel}\label{sec:Bergman}
For general reproducing-kernel and Bergman-space theory, see \cite{Aronszajn,Krantz,Zhu}.
The preceding boundary construction depends on the choice of $\mu$. In contrast, ordinary Lebesgue volume provides an intrinsic Hilbert space on the coefficient domain. We develop two complementary expansions of its kernel: one by finite-dimensional torus weights and another by matrix-weighted spaces on the bivariate base. We use the standard reproducing-kernel framework of \cite{Krantz,Zhu}.

\subsection{Holomorphic realization and polynomial density}
Write $dV$ for Lebesgue measure on $\C^7$ and $v=\operatorname{Vol}(\G)$. The space $A^2(\G)=\mathcal O(\G)\cap L^2(\G,dV)$ is equipped with the volume inner product, linear in the first variable. The following local estimate is the foundation of the kernel construction.
\begin{lem}\label{lem:Bergman-evaluations}
For every compact $E\subset\G$ and $r>0$ such that $B(\textbf{x},r)\subset\G$ for all $\textbf{x}\in E$, one has
\[\sup_{\textbf{x}\in E}|f(\textbf{x})|^2\leq \frac{7!}{\pi^7r^{14}}\|f\|_{A^2}^2.\]
In particular, $A^2(\G)$ is a reproducing kernel Hilbert space.
\end{lem}
\begin{proof}
The mean-value inequality for the subharmonic function $|f|^2$ on the Euclidean ball gives the estimate, since its volume is $\pi^7r^{14}/7!$. A Cauchy sequence in the volume norm is therefore locally uniformly Cauchy and has a holomorphic limit. Its $L^2$ limit agrees almost everywhere with this holomorphic limit, by passage to an almost everywhere convergent subsequence. Thus $A^2(\G)$ is closed in $L^2$. Boundedness of evaluations and the Riesz representation theorem give the kernel $K_{\G}$.
\end{proof}

The weighted torus symmetry is especially useful because ordinary monomials of different multidegrees are orthogonal even though those of the same multidegree need not be. Put $\mathcal A_m=\operatorname{span}\{\textbf{x}^\alpha:d(\alpha)=m\}$, with the volume norm.
\begin{lem}\label{lem:Bergman-polynomial-density}
The operators $R_{\boldsymbol\omega}f=f\circ L_{\boldsymbol\omega}$ form a strongly continuous unitary representation of $\T^3$ on $A^2(\G)$. Moreover,
\[A^2(\G)=\bigoplus_{m\in\N^3}\mathcal A_m,\qquad
\mathcal Q_m f=\int_{\T^3}\overline{\boldsymbol\omega^m}R_{\boldsymbol\omega}f\,dm_3(\boldsymbol\omega)\]
is the orthogonal projection onto $\mathcal A_m$. In particular, polynomials are dense.
\end{lem}
\begin{proof}
The diagonal complex Jacobian of $L_{\boldsymbol\omega}$ has unimodular determinant, so change of variables gives unitarity. Strong continuity follows first on continuous compactly supported functions by dominated convergence and then on $L^2$ by density and unitarity. Restriction gives the assertion on the closed holomorphic subspace. Haar orthogonality shows that the displayed Bochner integrals, defined for all $m\in\mathbb Z^3$, are mutually orthogonal self-adjoint projections. On a small polydisc about zero, expand $f=\sum_\alpha c_\alpha\textbf{x}^\alpha$. Uniform convergence on smaller polydiscs permits termwise integration, giving $\mathcal Q_m f=\sum_{d(\alpha)=m}c_\alpha\textbf{x}^\alpha$. The sum is finite, since $|\alpha|\leq m_1+m_2+m_3$, and is zero if a component of $m$ is negative. The identity theorem extends this formula to the connected domain. Conversely each monomial of weight $m$ is fixed by $\mathcal Q_m$. If $f$ is orthogonal to all these spaces, then every Fourier coefficient of the continuous function $\boldsymbol\omega\mapsto\langle R_{\boldsymbol\omega}f,g\rangle$ vanishes for each $g$. Completeness of torus characters gives zero identically, hence $\langle f,g\rangle=0$ at the identity. This proves the decomposition.
\end{proof}

\subsection{Moment matrices and kernel expansion}
Retain the row $p_m$ and the ordering of monomials from the Hardy-space construction. The same algebraic basis now carries a different Gram matrix.
\begin{thm}\label{bergman}
For $m\in\N^3$, put
\[B_m=\int_{\G}p_m(\textbf{x})^*p_m(\textbf{x})\,dV(\textbf{x}).\]
Each $B_m$ is positive definite, and
\[K_{\G}(\textbf{x},\textbf{y})=\sum_{m\in\N^3}p_m(\textbf{x})B_m^{-1}p_m(\textbf{y})^*.\]
The series converges absolutely and locally uniformly on $\G\times\G$.
\end{thm}
\begin{proof}
For a nonzero column $c$, $c^*B_mc=\int_{\G}|p_mc|^2dV>0$, since distinct monomials are linearly independent and a nonzero polynomial cannot vanish on an open set. The entries of $q_m=p_mB_m^{-1/2}$ form an orthonormal basis of $\mathcal A_m$, because $\int q_m^*q_m\,dV=I$. The preceding decomposition gives a complete orthonormal basis by collecting these entries. The reproducing-vector expansion therefore gives the claimed formula. For convergence, write $D_r(\textbf{x})=\sum_{|m|\leq r}\|q_m(\textbf{x})\|_2^2$. Parseval gives $D_r\nearrow K_{\G}(\textbf{x},\textbf{x})$. Local evaluation bounds and Cauchy estimates imply that the unit ball is locally equicontinuous, so evaluation vectors vary continuously in norm and the diagonal kernel is continuous. Dini's theorem gives uniform convergence of $D_r$ on compact sets. Cauchy--Schwarz bounds the sum of absolute values of the omitted basis products by
\[\big(K_{\G}(\textbf{x},\textbf{x})-D_r(\textbf{x})\big)^{1/2}
\big(K_{\G}(\textbf{y},\textbf{y})-D_r(\textbf{y})\big)^{1/2}.\]
This tends uniformly to zero on compact products and proves the assertion.
\end{proof}

The zero weight and the torus characters yield useful normalization identities.
\begin{cor}\label{cor:Bergman-invariance}
For $\boldsymbol\omega\in\T^3$,
\[K_{\G}(L_{\boldsymbol\omega}\textbf{x},L_{\boldsymbol\omega}\textbf{y})=K_{\G}(\textbf{x},\textbf{y}),\qquad K_{\G}(\textbf{x},0)=v^{-1}.\]
Consequently $f(0)=v^{-1}\int_{\G}f\,dV$ and $|f(0)|^2\leq v^{-1}\|f\|_{A^2}^2$, with optimal constant.
\end{cor}
\begin{proof}
Each summand in Theorem \ref{bergman} is invariant because $p_m(L_{\boldsymbol\omega}\textbf{x})=\boldsymbol\omega^m p_m(\textbf{x})$. At zero only $p_0=1$ survives, and $B_0=v$. Reproduction and Cauchy--Schwarz give the remaining assertions; constant functions attain equality.
\end{proof}

The following low-weight examples illustrate the non-diagonal nature of the moment construction.
\begin{ex}
For $m=(1,0,0)$ the contribution is $x_1\overline{y_1}/\int_{\G}|x_1|^2dV$, and the analogous formulas hold for the other singleton weights. For $m=(1,1,0)$ put $p_m=(x_1x_2,x_{12})$ and write
\[B_m=\begin{pmatrix}a&b\\\bar b&c\end{pmatrix},\quad a=\int|x_1x_2|^2dV,\quad b=\int\overline{x_1x_2}x_{12}dV,\quad c=\int|x_{12}|^2dV,\]
where the integrals are over $\G$. The contribution is
\[\frac{cx_1x_2\overline{y_1y_2}-bx_1x_2\overline{y_{12}}-\bar b x_{12}\overline{y_1y_2}+ax_{12}\overline{y_{12}}}{ac-|b|^2}.\]
For $m=(1,1,1)$ the row is $(x_1x_2x_3,x_1x_{23},x_2x_{13},x_3x_{12},t)$ and the contribution uses a positive definite $5\times5$ matrix. Boundary reflection identities do not hold in the interior and cannot be used to replace these volume moments by boundary moments.
\end{ex}

\subsection{Convex fibres and volume moments}
The stability description separates the first two variables from the third. Group the coordinates as $\textbf{q}=(x_1,x_2,x_{12})$ and $\textbf{a}=(x_3,x_{13},x_{23},t)$. Write $\mathbb E$ for the stable bivariate coefficient domain and
\[Q_{\textbf{q}}=1-x_1u-x_2v+x_{12}uv,\qquad P_{\textbf{a}}=x_3-x_{13}u-x_{23}v+tuv.\]
The following description identifies the geometry of the fibres.
\begin{prop}\label{prop:Bergman-fibre}
One has $\G=\{(\textbf{q},\textbf{a}):\textbf{q}\in\mathbb E,\ \textbf{a}\in F_{\textbf{q}}\}$, where $F_{\textbf{q}}$ is the open unit ball of the norm
\[\|\textbf{a}\|_{\textbf{q}}=\sup_{(u,v)\in\T^2}|P_{\textbf{a}}(u,v)/Q_{\textbf{q}}(u,v)|.\]
In particular, every fibre is bounded, balanced and convex.
\end{prop}
\begin{proof}
Setting the third variable equal to zero in the stable polynomial shows that $Q_{\textbf{q}}$ is nonvanishing on the closed bidisc. For each fixed $(u,v)$ there, $Q-wP$ has no zero for $|w|\leq1$ precisely when $|P/Q|<1$. The quotient is holomorphic on a neighborhood of the closed bidisc, so successive applications of the maximum modulus principle reduce the supremum to $\T^2$. Compactness gives strict inequality for the supremum. The displayed functional is homogeneous and subadditive by linearity of $P$; if it is zero, all four Fourier coefficients of $P$ vanish. It is therefore a norm, and its open unit ball has the stated properties by finite-dimensional norm equivalence.
\end{proof}

Quantitative norm equivalence controls the variation of the fibres with the base point.
\begin{prop}\label{prop:fibre-norm-estimates}
Let $\delta_{\textbf{q}}=\min_{\T^2}|Q_{\textbf{q}}|>0$ and $M_{\textbf{q}}=\max_{\T^2}|Q_{\textbf{q}}|$. Then
\[\frac{\|\textbf{a}\|_2}{M_{\textbf{q}}}\leq\|\textbf{a}\|_{\textbf{q}}\leq\frac{2\|\textbf{a}\|_2}{\delta_{\textbf{q}}}.\]
In particular $B(0,\delta_{\textbf{q}}/2)\subset F_{\textbf{q}}\subset B(0,M_{\textbf{q}})$ in $\C^4$.
\end{prop}
\begin{proof}
Parseval for the four characters $1,u,v,uv$ gives $\|P_{\textbf{a}}\|_{L^2(m_2)}=\|\textbf{a}\|_2$, where $m_2$ is normalized Haar measure. Hence $\|P_{\textbf{a}}\|_\infty\geq\|\textbf{a}\|_2$. The triangle and Cauchy--Schwarz inequalities give the upper bound $\|P_{\textbf{a}}\|_\infty\leq2\|\textbf{a}\|_2$. Dividing by the appropriate extremal values of $|Q|$ proves both inequalities and the inclusions.
\end{proof}

The coordinate grouping preserves Lebesgue measure and gives a lower-dimensional integral representation of every moment.
\begin{prop}\label{prop:fibre-moment-integral}
For each $m$,
\[B_m=\int_{\mathbb E}\int_{F_{\textbf{q}}}p_m(\textbf{q},\textbf{a})^*p_m(\textbf{q},\textbf{a})\,dV_4(\textbf{a})\,dV_3(\textbf{q}).\]
In particular $v=\int_{\mathbb E}\operatorname{Vol}_4(F_{\textbf{q}})\,dV_3(\textbf{q})$.
\end{prop}
\begin{proof}
The regrouping is a coordinate permutation, so its real Jacobian has absolute value one. The domain is open and bounded, and all monomial products are integrable. Fubini's theorem applied entrywise proves the formula. The zero weight gives the volume identity.
\end{proof}

\subsection{Matrix-weighted Bergman spaces on the base}
The balanced fibres permit a second decomposition, by ordinary degree in the four fibre variables. For $k\geq0$ let $r_k(\textbf{a})=(\textbf{a}^\beta)_{|\beta|=k}$ be a row of length $d_k=\binom{k+3}{3}$ and set
\[W_k(\textbf{q})=\int_{F_{\textbf{q}}}r_k(\textbf{a})^*r_k(\textbf{a})\,dV_4(\textbf{a}).\]
The following regularity statement ensures that these weights are suitable for holomorphic Hilbert spaces.
\begin{lem}\label{lem:weight-continuity}
Each $W_k$ is continuous and positive definite on $\mathbb E$. On every compact subset of $\mathbb E$, its smallest eigenvalue is bounded away from zero.
\end{lem}
\begin{proof}
Positive definiteness follows from independence of monomials on the open fibre. The fibre norm is jointly continuous in $(\textbf{q},\textbf{a})$ by compactness of the torus and nonvanishing of $Q$. If $\textbf{q}_n\to\textbf{q}$, the fibre indicators converge pointwise except on the unit sphere of the limiting norm. This sphere has Lebesgue measure zero: on every Euclidean radial ray it consists of a single radius, so polar integration gives zero. All fibres in a compact neighborhood are contained in a common Euclidean ball by Proposition \ref{prop:fibre-norm-estimates}. Dominated convergence proves continuity of each matrix entry. Continuity of the smallest eigenvalue and compactness prove the final assertion.
\end{proof}

Define $A^2(\mathbb E,W_k)$ to consist of holomorphic columns $h$ of length $d_k$ with finite squared norm $\int_{\mathbb E}h^*W_kh\,dV_3$. The weight is locally bounded below, so local mean-value estimates give bounded vector evaluations. The same completeness argument as in Lemma \ref{lem:Bergman-evaluations}, now using the weighted $L^2$ norm, gives a Hilbert space. The next theorem identifies its precise role in the full Bergman space.
\begin{thm}\label{thm:matrix-weighted-fibre}
There is an orthogonal decomposition
\[A^2(\G)=\bigoplus_{k\geq0}\mathcal B_k,\qquad \mathcal B_k=\{r_k(\textbf{a})h(\textbf{q}):h\in A^2(\mathbb E,W_k)\}.\]
The map $\mathcal J_kh=r_kh$ is unitary onto $\mathcal B_k$.
\end{thm}
\begin{proof}
The circle action $(\textbf{q},\textbf{a})\mapsto(\textbf{q},\lambda\textbf{a})$ preserves the domain and volume. Its Fourier projections are $\mathcal F_kf=\int_{\T}\bar\lambda^k f(\textbf{q},\lambda\textbf{a})\,dm(\lambda)$. Taylor expansion near the zero section gives
\[\mathcal F_kf=\sum_{|\beta|=k}\frac{\partial_{\textbf{a}}^\beta f(\textbf{q},0)}{\beta!}\textbf{a}^\beta\]
for $k\geq0$, and zero for negative $k$. The coefficient functions are holomorphic in the base; the identity theorem on each connected fibre extends the formula to the entire fibre. Fubini gives
\[\|r_kh\|_{A^2(\G)}^2=\int_{\mathbb E}h(\textbf{q})^*W_k(\textbf{q})h(\textbf{q})\,dV_3.\]
Thus the range of each Fourier projection is precisely $\mathcal B_k$ and the stated map is unitary. Completeness of circle characters, as in Lemma \ref{lem:Bergman-polynomial-density}, gives the orthogonal sum.
\end{proof}

The matrix-valued kernels of the base spaces yield a second exact representation of the full kernel.
\begin{cor}\label{cor:fibre-Bergman-kernel}
Let $\mathcal K_k$ be the matrix reproducing kernel of $A^2(\mathbb E,W_k)$. Then
\[K_{\G}((\textbf{q},\textbf{a}),(\textbf{q}',\textbf{a}'))=\sum_{k\geq0}r_k(\textbf{a})\mathcal K_k(\textbf{q},\textbf{q}')r_k(\textbf{a}')^*.\]
The series converges absolutely and locally uniformly. In particular the restriction to the zero section is the scalar weighted Bergman kernel on $\mathbb E$ with weight $W_0(\textbf{q})=\operatorname{Vol}_4(F_{\textbf{q}})$.
\end{cor}
\begin{proof}
The evaluation bounds following Lemma \ref{lem:weight-continuity} give the matrix kernel by Riesz representation. Transporting its evaluation vectors through $\mathcal J_k$ gives the displayed summand as the reproducing kernel of $\mathcal B_k$. Orthogonal summation gives the formula, with absolute local uniform convergence by the diagonal-tail argument of Theorem \ref{bergman}. At the zero section all positive-degree rows vanish and $r_0=1$, proving the final assertion.
\end{proof}

\subsection{Comparison with the Hardy kernel}
The volume domination established earlier also has a finite-dimensional formulation. This formulation is useful for comparing individual homogeneous kernel terms rather than just the complete kernels.
\begin{prop}\label{prop:moment-matrix-comparison}
For every $m\in\N^3$,
\[B_m\leq 2v A_m,\qquad A_m^{-1}\leq 2v B_m^{-1}.\]
In particular $p_m(\textbf{x})(2vB_m^{-1}-A_m^{-1})p_m(\textbf{y})^*$ is a positive semidefinite kernel.
\end{prop}
\begin{proof}
Apply the normalized volume domination to $p=p_mc$ for an arbitrary column $c$. This gives $c^*B_mc\leq2v c^*A_mc$. Both matrices are strictly positive definite, so inversion reverses the order. The kernel assertion follows by taking the positive square root of $2vB_m^{-1}-A_m^{-1}$ and writing the kernel as a Gram product.
\end{proof}

Summing the homogeneous comparisons recovers the kernel inequality of the preceding Hardy section, now with an independent proof by moment matrices.
\begin{cor}\label{cor:kernel-comparison}
The inclusion $J:H^2_\mu\to A^2(\G)$ is injective with dense range and $\|J\|^2\leq2v$. The kernel $2vK_{\G}-S_\mu$ is positive semidefinite.
\end{cor}
\begin{proof}
The norm estimate and injectivity follow from Theorem \ref{thm:Hardy-realization} after rescaling volume. The range contains polynomials, dense by Lemma \ref{lem:Bergman-polynomial-density}. The kernel assertion follows by summing the positive kernels of Proposition \ref{prop:moment-matrix-comparison}; the locally uniform convergence of both expansions permits passage to the limit in every finite Gram matrix. Equivalently, $J^*K_{\textbf{y}}=S_{\textbf{y}}$ and the same inequality follows from the bound on $J$.
\end{proof}

\begin{rem}
The two Bergman kernel expansions are exact, but do not evaluate the volume moments or the matrix-weighted base kernels in closed form. The Hardy comparison depends on the specified boundary measure, whereas the Bergman constructions do not.
\end{rem}

\end{document}